\documentclass[final]{amsart}
\usepackage[backend=biber,style=alphabetic,natbib=true]{biblatex}
\usepackage{photon-journal}
\hypersetup{pdftitle={A Multifidelity Monte Carlo Framework for Estimating Expectations of Photon Dose Functionals Under Uncertainty},
pdfauthor={Catharine Clark; Daniel K. Hajnal; Mohammad Hussein; Ana Lourenco; Tristan Pryer}}

\author{Catharine H. Clark\textsuperscript{1,2,3,4}}
\author{D\'aniel K. Hajnal\textsuperscript{5}}
\author{Mohammad Hussein\textsuperscript{6}}
\author{Ana Louren\c{c}o\textsuperscript{3}}
\author{Tristan Pryer\textsuperscript{5}}
\newcommand{\photonaffiliations}{\textsuperscript{1} Radiotherapy Physics, University College London Hospitals NHS Foundation Trust, London, UK.\\
\textsuperscript{2} Department of Medical Physics and Biomedical Engineering, University College London, London, UK.\\
\textsuperscript{3} Radiotherapy and Radiation Dosimetry Group, National Physical Laboratory, Teddington, UK.\\
\textsuperscript{4} Radiotherapy Trials Quality Assurance (RTTQA) Group, UK.\\
\textsuperscript{5} Department of Mathematical Sciences, University of Bath, Bath, UK.\\
\textsuperscript{6} King Khalid University Medical City, Abha, Saudi Arabia.}

\definecolor{mcblue}{HTML}{0072B2}
\definecolor{cccgrey}{HTML}{666666}
\definecolor{mforange}{HTML}{D55E00}
\definecolor{pilotfour}{HTML}{8DA0CB}
\definecolor{pilotten}{HTML}{E5A06B}
\definecolor{pilothundred}{HTML}{66C2A5}
\newcommand{\plotkey}[2]{\textcolor{#1}{\rule[0.4ex]{1.3em}{0.8pt}}\,#2}

\begin{document}
\title[Multifidelity estimation of photon dose functionals] {A
  Multifidelity Monte Carlo Framework for Estimating Expectations of
  Photon Dose Functionals Under Uncertainty}
\begin{abstract}
  Assessing photon radiotherapy plans under uncertain delivery
  requires estimates of expected target irradiation, target coverage
  and dose to sensitive organs. These quantities are functionals of a
  spatial dose field, and nonlinear coverage statistics must be
  evaluated for each physical input. Repeated high-fidelity Monte
  Carlo transport calculations can make this expectation-estimation
  problem expensive. We combine them with correlated, less costly
  collapsed cone convolution--superposition calculations through an
  independently piloted multifidelity estimator.  The pilot learns a
  control coefficient and selects the sampling allocation, while
  additional collapsed cone observations estimate the control
  expectation. An exact conditional variance decomposition accounts
  jointly for the learned coefficient and allocation; averaging over
  the pilot gives the unconditional variance. Independent estimation
  samples also provide an unbiased variance estimator. Paired
  clinical dose-engine responses demonstrate substantial gains in
  estimation efficiency for target and organ-at-risk summaries,
  including nonlinear dose-volume measures. Numerical benchmarks
  with exact reference expectations connect these gains to the finite
  cost of learning the sampling design. The results show how
  inexpensive clinical dose calculations can support more precise
  Monte Carlo-based uncertainty assessment with explicit variance
  accounting.
\end{abstract}
\maketitle

\section{Introduction}
\label{sec:introduction}

A photon radiotherapy plan specifies how radiation is delivered to a
target while controlling exposure of surrounding healthy tissue. Its
assessment relies on a calculated spatial distribution of absorbed
dose. Delivery geometry, patient positioning and anatomical variation
can change that distribution, so the quality of a plan also depends on
its response to uncertain physical inputs. Robust and probabilistic
planning methods make these uncertainties part of the mathematical
assessment of treatment
\citep{unkelbach2018robust,wright2026robust}. This creates a
computational problem. Clinically useful summaries must be evaluated
across the possible inputs, with enough precision to distinguish
properties of the plan from error in their statistical estimation.

The summaries of interest describe average target irradiation, the
dose covering a prescribed fraction of the target, and localised high
doses in sensitive organs. They are functionals of the dose
field. Coverage and hottest-volume doses depend on the ordering of
doses throughout a region, so they are nonlinear even when the
underlying field is represented on a fixed voxel grid. The expectation
of such a statistic generally differs from the statistic evaluated on
the expected dose field. Consequently, averaging fields before
assessing coverage changes the quantity being estimated. Expected
dose-volume measures describe average plan quality under a specified
uncertainty law; probabilities of violating clinical constraints
describe a separate aspect of robustness. Accurate estimation of the
former is a useful component of uncertainty assessment in its own
right.

Monte Carlo (MC) dose engines model the coupled transport of photons
and secondary charged particles through heterogeneous tissue. Their
physical scope makes them valuable for treatment planning, especially
where density interfaces and lateral energy transport affect dose
\citep{verhaegen2003monte,chetty2007report}. Accelerated
implementations reduce the expense of an individual solve
\citep{hissoiny2011gpumcd,jia2011gpu}, but uncertainty assessment
requires repeated solves over physical inputs. There is also
randomness within each solve in that a finite collection of particle
histories produces a noisy dose field. Such fluctuations can alter
dose-volume statistics \citep{sempau2000dvh}. The estimation target
must therefore specify both the physical uncertainty and the
finite-history output on which the functional is evaluated.

Collapsed cone convolution--superposition (CCC) provides an established
deterministic approximation based on primary energy release and dose-spread
kernels \citep{ahnesjo1989collapsed,ahnesjo1999dose}. Its computational cost
and transport approximations differ from those of MC. Comparisons in
heterogeneous media demonstrate that their predicted doses can differ
systematically \citep{krieger2005monte}. Nevertheless, the two engines
respond to the same delivery geometry and tissue configuration. If their
scalar dose summaries fluctuate together as those inputs change, a CCC
calculation supplies statistical information about the corresponding MC
response. This relationship motivates combining the engines for expectation
estimation while retaining the MC response as the target.

The appropriate comparison is therefore between scalar responses
across uncertain inputs. Agreement of dose fields at a nominal plan
configuration addresses a different question from whether their
coverage statistics fluctuate together under perturbations. Changes in
voxel ordering can alter a threshold's sensitivity, making the
statistical relationship specific to the functional and region being
assessed. An inexpensive engine is useful as a control when it
predicts this variation sufficiently well to offset its evaluation
cost. Clinically derived nonlinear responses therefore provide an
informative test of multifidelity sampling. Their usable correlation
reflects both the dose calculation and the subsequent clinical
aggregation.

Classical control variates use a correlated auxiliary response to
explain part of the sampling fluctuation in an estimator. When the
auxiliary expectation is known, subtracting its centred response
preserves the target mean, and regression determines the coefficient
that minimises variance \citep{glasserman2004monte}. A clinical dose
engine supplies evaluations of an auxiliary response, whereas its
expectation over uncertain delivery is itself an integration
problem. Estimating that expectation introduces an additional variance
contribution. \citet{pasupathy2012control} analyse this
estimated-control-mean setting, showing how the auxiliary experiment
changes the optimal combination. Thus correlation and mean discrepancy
play different roles. Correlation provides variance reduction, while
estimating the control mean provides the centring needed to preserve
the target.

Multifidelity Monte Carlo places this construction in a model-management
framework. Computational effort is distributed across models according to
their evaluation costs and statistical relationships. The allocation
analysis of \citet{peherstorfer2016optimal}, and the broader synthesis of
\citet{peherstorfer2018survey}, explain how inexpensive models can improve
statistical accuracy at fixed cost. Approximate control variates generalise
the coupling of estimated control expectations and permit different
patterns of shared and independent samples
\citep{gorodetsky2020generalized}. These results establish the population
variance and allocation principles on which the present two-level
construction is based.

Learning the statistical relationships from a preliminary paired
sample, or pilot, introduces a further layer of uncertainty. A
regression coefficient estimated from limited observations has a
sampling distribution, and its error affects the variance reduction
actually obtained. \citet{pham2022ensemble} account for estimated
weights through ensemble approximate-control-variate estimators and
analyse their variance under Gaussian assumptions. Learning also
consumes evaluations that could otherwise contribute to the final
estimate. Explore-then-commit methods treat this competition as part
of estimator design. An initial stage learns model relationships, and
the remaining resources are assigned to estimation
\citep{xu2022bandit,dixon2026exploration}. This literature establishes
the importance of finite learning cost as well as uncertainty in the
statistics used to allocate samples.

For an independently piloted estimator, these issues meet in a precise
probabilistic question. The same pilot observations determine both the
regression coefficient and the sample counts. Those quantities are
therefore dependent, even though the pilot is independent of subsequent
estimation samples. A population-optimal, or oracle, variance describes the
opportunity offered by known statistics. Characterising the implemented
procedure requires the variance at the coefficient and counts actually
selected, with the pilot expenditure included in the available budget.
Conditioning on the pilot fixes the design and makes this calculation
explicit. Averaging the resulting conditional variance then retains the
joint dependence of the learned coefficient and allocation.

The application also connects to existing multifidelity work in mathematical
medicine. \citet{vitullo2025radiotherapy} combine a full-order
microcirculation model with a learned reduced model to estimate oxygen
transfer and radiotherapy-related responses, balancing model construction
and sampling costs. Photon dose assessment offers a complementary setting
in which clinical engines already provide high- and low-fidelity fields
for the same physical input. Each field yields several dose summaries.
Multi-output allocation and covariance constructions can exploit such
collections jointly \citep{croci2023multioutput,dixon2024covariance}.
Here the estimator and its allocation are formulated for a selected scalar
functional, allowing the response-specific regression and finite-pilot
effects to be examined directly.

We analyse an independently piloted two-level estimator for these dose
functionals, starting from established estimated-mean control-variate and
oracle-allocation results. The main finite-pilot identity separates oracle
variance at the realised counts from the contribution of the coefficient
error, with both terms averaged jointly over the pilot. A bounded
coefficient rule supplies finite moments, and fresh paired and additional
CCC observations yield an unbiased a posteriori variance estimator. The
analysis applies to square-integrable responses, including nonlinear
dose-volume functionals. A finite-history functional estimate and a
conditional-mean decomposition connect the statistical target and its
usable correlation to MC tally variability.

The clinical evaluation uses paired MC and CCC fields calculated in
RayStation, a clinical treatment-planning system, for contrasting
vertebral plans. Target irradiation, coverage and spinal-cord hot-spot
summaries provide distinct responses to delivery perturbations. Direct
sampling of responses and continuous sampling of scalar
interpolants supply complementary retrospective benchmarks with
exactly computable reference expectations. Relative engine costs
ground the comparison, while the experiments examine absolute
estimation error, allocation, response-model robustness and
uncertainty reporting. The analysis and clinical evidence show how
correlated deterministic dose calculations can improve estimation of
expected MC plan-quality summaries after accounting for the cost and
statistical effects of learning the design.

The rest of the paper is set out as follows: Section~\ref{sec:models}
defines the dose fields, functionals and estimation
target. Sections~\ref{sec:twolevel} and~\ref{sec:pilot} develop the
estimator, allocation and finite-pilot variance analysis. The clinical
and controlled experiments in Section~\ref{sec:experiments} lead to
the implications for uncertainty assessment discussed in
Section~\ref{sec:discussion}.

\section{Photon dose models and quantities of interest}
\label{sec:models}

We describe the dose fields returned by the two models before defining the
clinical summaries to be averaged. Physical uncertainty changes the input
to both engines, while particle-history randomness is an additional source
of variation in the MC field. The resulting scalar response law will be
the input to the statistical construction.

\subsection{Physical uncertainty and photon transport}

Let $\Theta$ be a random physical input with law $\mathbb P_\Theta$ on a
measurable space $\mathsf T$. Its components may describe delivery geometry,
material parameters or other quantities varied between dose calculations.
For a fixed realisation $\theta$, let $\mathcal D\subset\mathbb R^3$ be the
calculation domain, $E$ photon energy and $\omega\in\mathbb S^2$ a flight
direction. The stationary angular photon flux $\psi_\theta(x,E,\omega)$
satisfies the linear transport equation
\begin{equation}
\begin{split}
 \omega\cdot\nabla_x\psi_\theta(x,E,\omega)
 +\Sigma_{t,\theta}(x,E)\psi_\theta(x,E,\omega)
 ={}& q_\theta(x,E,\omega)\\
 &+\int_0^\infty\int_{\mathbb S^2}
 \Sigma_{s,\theta}(x,E',\omega'\!\to E,\omega)
 \psi_\theta(x,E',\omega')\,d\omega'\,dE'.
\end{split}
\label{eq:transport}
\end{equation}
Here $\Sigma_t$ is the macroscopic total interaction coefficient (cross section),
$\Sigma_s$ is the differential photon-scattering coefficient, and $q$
is a volumetric source. An incoming boundary flux specifies
irradiation at the boundary where $\omega\cdot n(x)<0$, with $n$ the
outward normal. Source and boundary data include the prescribed
delivery normalisation. Dependence on $\theta$ may enter these data
and the interaction coefficients. The total interaction coefficient
has units of inverse length; the scattering term integrates over
incoming energy and direction.

Absorbed dose is energy deposited per unit mass. Photon interactions
initiate secondary charged-particle transport, so a dose calculation
combines photon transport with the subsequent deposition of energy by
the coupled cascade.  The photon angular flux in \eqref{eq:transport}
is therefore an ingredient of the dose model, rather than a local
expression for absorbed dose.  MC dose engines account for the energy
transported and deposited by the coupled photon--electron histories
\citep{verhaegen2003monte,chetty2007report}. Throughout, mass density
is written $\varrho$.

\subsection{History-based MC dose scoring}

Represent dose on a fixed grid of $n_{\mathrm{vox}}$ volume elements, or
voxels, indexed by $\mathcal V=\{1,\ldots,n_{\mathrm{vox}}\}$. Write
$V_v\subset\mathcal D$ for the spatial cell associated with index $v$.
Its mass is positive and given by
\begin{equation*}
 m_v(\theta)=\int_{V_v}\varrho_\theta(x)\,dx>0.
\end{equation*}
A primary history includes its photons, secondary particles and all
associated transport randomness. Let $E_v(\theta,U)$ be the energy deposited
in voxel $v$ by that history, and let $W(\theta,U)$ include the source and
statistical weights needed for the chosen delivery normalisation. Its
source-normalised dose contribution is
\begin{equation*}
 Y_v(\theta,U)=\frac{W(\theta,U)E_v(\theta,U)}{m_v(\theta)}.
\end{equation*}
With energy in joules and mass in kilograms, $Y_v$ is expressed in grays (Gy).
The vector $Y=(Y_v)_{v\in\mathcal V}$ collects the contributions to every
voxel. For a fixed positive integer $N$, take independent primary histories
$U_1,\ldots,U_N$ conditional on $\Theta=\theta$. The high-fidelity field is
\begin{equation}
 D_N^{(H)}(\theta,U_{1:N})
 =\frac1N\sum_{i=1}^N Y(\theta,U_i).
\label{eq:history-score}
\end{equation}
Assume that $Y$ has finite conditional second moments. Define the
conditional mean dose vector and
single-history covariance matrix by
\begin{equation*}
 d_H(\theta)=\mathbb E_U[Y(\theta,U)],\qquad
 \Gamma(\theta)=\operatorname{Cov}_U(Y(\theta,U)),
\end{equation*}
The conditional moments of the averaged field are then
\begin{equation}
 \mathbb E_U[D_N^{(H)}\mid\Theta=\theta]=d_H(\theta),\qquad
 \operatorname{Cov}_U(D_N^{(H)}\mid\Theta=\theta)=\frac{\Gamma(\theta)}N.
\label{eq:conditional-dose-moments}
\end{equation}
Here the subscript $U$ means that the physical input is held fixed while
averaging over particle histories. In particular, the conditional variance
in voxel $v$ is $\Gamma_{vv}(\theta)/N$.

The covariance matrix need not be diagonal. One primary history may deposit
energy in several voxels, correlating their tally errors. This matters for
functionals of the whole dose vector as their tally variability cannot in
general be reconstructed from independent voxel-error assumptions.

\subsection{Collapsed cone convolution--superposition}

CCC approximates energy transport using primary energy release and
precomputed dose-spread kernels. The total energy released per unit mass,
or TERMA, is denoted $T_\theta(y)$. It is obtained from the attenuated primary
photon fluence and interaction data. If $R_\theta(y,E)$ denotes primary
energy release per unit volume and energy, then
\begin{equation*}
 T_\theta(y)=\frac1{\varrho_\theta(y)}
             \int_0^\infty R_\theta(y,E)\,dE.
\end{equation*}
This definition separates the release of secondary energy from its
subsequent transport to a scoring location.

A schematic convolution--superposition representation is
\begin{equation}
 d_L(x;\theta)
 =\frac1{\varrho_\theta(x)}
   \int_{\mathcal D}\varrho_\theta(y)T_\theta(y)
   K_\theta(x\leftarrow y)\,dy.
\label{eq:ccc}
\end{equation}
The kernel $K_\theta(x\leftarrow y)$ describes the fraction of released
energy deposited per unit volume near $x$ from a release at $y$. Its units
are inverse volume. Thus $\varrho T$ has units of energy per volume and the
right-hand side of \eqref{eq:ccc} has units of energy per mass. Spectral
weighting and material dependence are understood as part of the effective
kernel. In a homogeneous medium, translation-invariant kernels give the
usual convolution form; spatially varying density gives a superposition
model.

Radiological pathlengths approximate changes in attenuation and secondary
energy transport along a ray. A water-equivalent distance from $y$ to $x$,
with $\omega=(x-y)/|x-y|$, is
\begin{equation}
 t_{\mathrm{rad}}(x,y)
 =\int_0^{|x-y|}\frac{\varrho_\theta(y+s\omega)}{\varrho_w}\,ds,
\label{eq:radiological-path}
\end{equation}
where $\varrho_w$ is a reference water density. The collapsed-cone
approximation groups energy transport into a finite set of solid-angle
cones and transports it along their representative directions. Density
scaling, kernel construction and angular collapse replace the detailed
coupled particle histories by an efficient deterministic approximation
\citep{ahnesjo1989collapsed,ahnesjo1999dose}. These approximations influence
lateral energy transport and charged-particle disequilibrium, particularly
near material interfaces and steep dose gradients. After representation
on the same voxel grid as the MC field, the low-fidelity dose vector is
denoted $d_L(\theta)$. Clinical summaries can therefore be evaluated with
the same functional on either engine's output.

\subsection{Volume-weighted scalar dose functionals}

A region of interest (ROI) is an anatomical or planning region over
which dose is assessed. The target ROI specifies the volume whose
irradiation is of interest; a planning target volume incorporates a
geometric margin around the clinical target
\citep{unkelbach2018robust}. A planning risk volume (PRV) similarly
includes a margin around an organ at risk. The clinical examples in
this work use a target ROI and a spinal-cord PRV.

Let $D=(D_v)_{v\in\mathcal V}$ be a dose vector and
$\mathcal R\subset\mathcal V$ the voxel indices intersecting an ROI. For
$v\in\mathcal R$, let $w_v\ge0$ be the physical intersection volume,
measured in cubic centimetres. This weight accounts for voxels intersected
only partly by the ROI boundary. Exclude zero-volume entries and denote
the total ROI volume by
\begin{equation*}
 W_{\mathcal R}=\sum_{v\in\mathcal R}w_v>0.
\end{equation*}
The volume-weighted mean describes average irradiation throughout the
region and is defined by
\begin{equation}
 \mathcal F_{\mathrm{mean},\mathcal R}(D)
 =\frac1{W_{\mathcal R}}\sum_{v\in\mathcal R}w_vD_v.
\label{eq:mean-dose}
\end{equation}
Coverage and localised high-dose exposure depend instead on the fraction
or volume receiving at least a given dose. For a prescribed physical volume
$0<a\le W_{\mathcal R}$, define the dose threshold of the hottest volume
$a$ by
\begin{equation}
 D_a^{\mathcal R}(D)
 =\sup\left\{d\in\mathbb R:
      \sum_{v\in\mathcal R}w_v\mathbf1_{\{D_v\ge d\}}\ge a\right\}.
\label{eq:hottest-volume}
\end{equation}
The indicator counts the ROI volume receiving at least $d$. The threshold
is the largest dose for which this volume still reaches $a$. It can be
computed by sorting voxel doses in descending order and accumulating their
volume weights until the cumulative volume first reaches $a$, including
ties and exact cumulative boundaries. Thus it is a weighted order statistic,
with its active voxel determined by dose ordering. Dose--volume nomenclature
specifies the volume or fraction in question explicitly
\citep{aapm2018tg263}.

Write $\mathcal T$ for the target ROI and $\mathcal S$ for the
spinal-cord PRV. The target-coverage dose $D_{95\%}^{\mathcal T}$ is
the threshold received by at least 95\% of the target volume. It uses
$a=0.95W_{\mathcal T}$ in \eqref{eq:hottest-volume}. Since most of the
target must reach this dose, the threshold is controlled by its
low-dose region. The spinal-cord PRV hot-spot dose
$D_{1\mathrm{cc}}^{\mathcal S}$ is the threshold for the hottest cubic
centimetre. It uses $a=1\,\mathrm{cm}^3$ and requires $W_{\mathcal
  S}\ge1\,\mathrm{cm}^3$.  The maximum PRV dose is $\max_{v\in\mathcal
  S:w_v>0}D_v$. These summaries use physical intersection volumes and
a common dose normalisation. The spinal-cord region in the clinical
examples is named \emph{Spinal Cord PRV}.

Although their active voxel ordering may change, these functionals are
stable under bounded dose perturbations. On the fixed voxel set,
$\|D-\widetilde D\|_\infty$ is the largest absolute difference between
corresponding voxel doses. Let $\mathbf1$ denote the vector of ones. If
$\|D-\widetilde D\|_\infty\le\delta$, the componentwise bounds are
\begin{equation*}
 D-\delta\mathbf1\le\widetilde D\le D+\delta\mathbf1.
\end{equation*}
The weighted mean, maximum and threshold \eqref{eq:hottest-volume} are
monotone in the dose vector and increase by $c$ when $c\mathbf1$ is added.
Applying these two properties to the bounds above proves
\begin{equation}
 |\mathcal F(D)-\mathcal F(\widetilde D)|
 \le\|D-\widetilde D\|_\infty.
\label{eq:functional-lipschitz}
\end{equation}
In words, if every voxel dose changes by at most $\delta$, each scalar
summary changes by at most $\delta$. This is a Lipschitz bound with
constant one. It holds even when voxel doses change order or become tied,
so it does not require a differentiable dose-volume threshold.

\subsection{Paired responses and the finite-history target}

Fix a scalar functional $\mathcal F$ and apply it to the two dose vectors
at a shared physical input. The resulting random responses and their
expectations are
\begin{equation}
 H=\mathcal F(D_N^{(H)}(\Theta,U)),\qquad
 L=\mathcal F(d_L(\Theta)),\qquad
 \mu_H=\mathbb E[H],\quad\mu_L=\mathbb E[L].
\label{eq:responses}
\end{equation}
Here $U$ collects the MC history randomness, independent between dose solves
conditional on their physical inputs. Pairing means that the engines share
$\Theta$ within an observation. The expectation $\mu_H$ averages over both
physical inputs and MC histories; it is the finite-history target of the
estimator analysis. The CCC expectation $\mu_L$ can differ from it. We
assume that $H$ and $L$ are square-integrable, written $H,L\in L^2$, and
that their population variances are positive whenever correlation or
regression coefficients are used.

To separate history averaging from physical uncertainty, define
\begin{equation*}
 h_N(\theta)=\mathbb E_U[\mathcal F(D_N^{(H)}(\theta,U))].
\end{equation*}
For a nonlinear functional this generally differs from
$\mathcal F(d_H(\theta))$, the functional of the mean dose field.
The Lipschitz result provides an explicit bound on that difference.
More generally, a Lipschitz constant $K_{\mathcal F}$ means that a maximum
voxel-dose change of $\delta$ changes the summary by at most
$K_{\mathcal F}\delta$; here it can be taken as one. Suppose
that $\mathcal F$ is $K_{\mathcal F}$-Lipschitz in the maximum norm on the
fixed finite voxel set, that \eqref{eq:conditional-dose-moments} holds, and
that $\operatorname{tr}\Gamma(\theta)<\infty$. Then
\begin{equation}
 \left|h_N(\theta)-\mathcal F(d_H(\theta))\right|
 \le K_{\mathcal F}\,
       \sqrt{\frac{\operatorname{tr}\Gamma(\theta)}N}.
\label{eq:tally-functional-bound}
\end{equation}
For the proof, the Lipschitz property bounds the functional difference
by $K_{\mathcal F}$ times the maximum dose error. The maximum norm is
bounded by the Euclidean norm, whose conditional second moment satisfies
\begin{equation*}
 \mathbb E_U\bigl[\|D_N^{(H)}(\theta,U)-d_H(\theta)\|_2^2\bigr]
 =\frac{\operatorname{tr}\Gamma(\theta)}{N}
\end{equation*}
by \eqref{eq:conditional-dose-moments}. Cauchy--Schwarz then gives
\eqref{eq:tally-functional-bound}. If
$\mathbb E_\Theta\sqrt{\operatorname{tr}\Gamma(\Theta)/N}<\infty$,
integration gives the analogous bound for the outer expectations.
A linear functional commutes exactly with history averaging; the bound
controls the possible finite-history shift for the nonlinear thresholds.

The estimation problem is therefore specified by a scalar functional, a
physical-input law and the output law of the chosen dose engine. In the
following construction, repeated paired observations of $(H,L)$ estimate
$\mu_H$ while exploiting their cross-engine statistical relationship.

\section{Two-level multifidelity estimator and cost-optimal allocation}
\label{sec:twolevel}

The statistical problem is now to estimate the scalar expectation $\mu_H$
using the paired response $(H,L)$. The CCC response serves as a control
whose fluctuations can explain part of the variation in $H$. To express
this relationship, define the population moments and regression coefficient
by
\begin{equation*}
 \sigma_H^2=\Var(H)>0,\qquad \sigma_L^2=\Var(L)>0,\qquad
 \sigma_{HL}=\Cov(H,L),\qquad
 \rho=\frac{\sigma_{HL}}{\sigma_H\sigma_L},\qquad
 \beta=\frac{\sigma_{HL}}{\sigma_L^2}.
\end{equation*}
The coefficient $\beta$ retains the sign of the covariance. The magnitude
$r=|\rho|$ determines the allocation opportunity, since either positive or
negative association can reduce variance.

\subsection{Known and estimated surrogate expectations}

Let $m_1\ge1$ be an integer and take $m_1$ independent copies $(H_i,L_i)$
of the paired response. The two
sample means are
\begin{equation*}
 \overline H_{m_1}=\frac1{m_1}\sum_{i=1}^{m_1}H_i,\qquad
 \overline L_{m_1}=\frac1{m_1}\sum_{i=1}^{m_1}L_i.
\end{equation*}
First suppose that the control expectation $\mu_L$ is known. For a fixed
coefficient $\alpha$, the classical control-variate estimator is
\begin{equation*}
 \widehat\mu_{\mathrm{known}}(\alpha)
 =\overline H_{m_1}-\alpha(\overline L_{m_1}-\mu_L).
\end{equation*}
The correction has zero expectation, so this estimator has mean $\mu_H$.
Its variance follows from the covariance within each pair:
\begin{equation*}
 \Var(\widehat\mu_{\mathrm{known}}(\alpha))
 =\frac1{m_1}(\sigma_H^2-2\alpha\sigma_{HL}+\alpha^2\sigma_L^2).
\end{equation*}
Minimising this quadratic gives the regression coefficient and the
corresponding variance,
\begin{equation*}
 \alpha_{\mathrm{known}}^*=\beta,\qquad
 \Var(\widehat\mu_{\mathrm{known}}(\beta))
 =\frac{\sigma_H^2}{m_1}(1-\rho^2).
\end{equation*}
Thus a control with either sign of correlation can explain a fraction of
the high-fidelity sampling variance \citep{glasserman2004monte}.

In the dose application, $\mu_L$ is itself unknown. For an integer
$m_2\ge1$, introduce independent copies
$\widetilde L_1,\ldots,\widetilde L_{m_2}$ of $L$, with this additional
batch independent of the paired sample. Their mean is
\begin{equation*}
 \widetilde{\overline L}_{m_2}
 =\frac1{m_2}\sum_{j=1}^{m_2}\widetilde L_j.
\end{equation*}
The paired stream measures cross-engine fluctuations; the additional
sample estimates the CCC expectation $\mu_L$ needed to centre the
multifidelity correction. Combining them
gives the estimated-control-mean estimator
\begin{equation}
 \widehat\mu_H(\alpha)
 =\overline H_{m_1}
  -\alpha\bigl(\overline L_{m_1}-\widetilde{\overline L}_{m_2}\bigr).
\label{eq:twolevel-estimator}
\end{equation}
For fixed $\alpha$, both low-fidelity averages have expectation $\mu_L$,
so their difference is centred and the estimator has expectation $\mu_H$.
This argument permits different MC and CCC expectations while requiring
the same low-fidelity marginal in both streams.

The paired contribution and the additional low-fidelity contribution are
independent. Expanding their variances gives
\begin{equation}
 \Var(\widehat\mu_H(\alpha))
 =\frac{\sigma_H^2}{m_1}-\frac{2\alpha\sigma_{HL}}{m_1}
   +\alpha^2\sigma_L^2\left(\frac1{m_1}+\frac1{m_2}\right).
\label{eq:variance-fixed-alpha}
\end{equation}
Compared with the known-mean case, estimating the control expectation adds
variance proportional to the squared coefficient. To minimise the total
variance at fixed counts, it is useful to define
\begin{equation}
 n_L=m_1+m_2,\qquad
 \tau=\frac{m_2}{m_1+m_2}=1-\frac{m_1}{n_L}.
\label{eq:counts-tau}
\end{equation}
Here $m_1$ counts paired MC/CCC observations, $m_2$ counts additional
independent CCC observations, and $n_L$ counts all main-run CCC evaluations.
The factor $\tau$ is the fraction of those low-fidelity evaluations in the
additional stream. Minimising \eqref{eq:variance-fixed-alpha} gives
\begin{equation}
 \alpha^*_{m_1,m_2}=\tau\beta,\qquad
 V_{\mathrm{or}}(m_1,m_2)
 =\frac{\sigma_H^2}{m_1}(1-\rho^2\tau)
 =\frac{\sigma_H^2(1-r^2)}{m_1}+\frac{\sigma_H^2r^2}{n_L}.
\label{eq:oracle-variance}
\end{equation}
The optimal coefficient is shrunk from $\beta$ to $\tau\beta$ because the
additional mean is estimated with error. Increasing its sample size reduces
that error and brings the coefficient towards the known-mean value. We
write $V_{\mathrm{or}}$ for the \emph{oracle variance}: the smallest variance
at these counts when the population moments are available. Completing the
square also identifies the loss at any other coefficient:
\begin{equation}
 \Var(\widehat\mu_H(\alpha))
 =V_{\mathrm{or}}(m_1,m_2)
  +\sigma_L^2\left(\frac1{m_1}+\frac1{m_2}\right)
      (\alpha-\tau\beta)^2.
\label{eq:quadratic-gap}
\end{equation}
This identity separates the quality of an allocation from the quality of
the coefficient used at that allocation. It will allow the same distinction
when both are learned from a pilot.

\subsection{Additive costs and the oracle ratio}

Let $c_H,c_L>0$ be fixed costs of a high- and low-fidelity evaluation. A
paired observation requires both evaluations and costs $c_H+c_L$. With a
main-run budget $B>0$, admissible counts satisfy
\begin{equation}
 m_1(c_H+c_L)+m_2c_L=m_1c_H+n_Lc_L\le B.
\label{eq:main-cost}
\end{equation}
The expression in terms of $n_L$ separates expenditure on MC evaluations
from expenditure on all CCC evaluations. Costs represent an additive
resource, such as evaluation time after fixed setup expenditure has been
removed. This model assigns the same marginal cost to each evaluation of
a given engine.

The following classical allocation calculation balances the two terms in
\eqref{eq:oracle-variance}. It treats counts as positive real numbers to
identify the optimum before integer constraints are imposed.

\begin{theorem}[Interior oracle allocation]
\label{thm:oracle-allocation}
Assume $H,L\in L^2$, $\sigma_H\sigma_L>0$, $0<r<1$, and fixed positive
costs. In the continuous relaxation of \eqref{eq:main-cost}, an interior
minimum with $n_L>m_1$ exists precisely when
\begin{equation}
 r>r_{\mathrm{int}}:=\sqrt{\frac{c_L}{c_H+c_L}}.
\label{eq:interior-threshold}
\end{equation}
Its ratio and variance are
\begin{equation}
 k_{\mathrm{or}}:=\frac{n_L}{m_1}
 =\frac{r}{\sqrt{1-r^2}}\sqrt{\frac{c_H}{c_L}},\qquad
 V^*_{\mathrm{or}}(B)
 =\frac{\sigma_H^2}{B}
   \left(\sqrt{(1-r^2)c_H}+r\sqrt{c_L}\right)^2.
\label{eq:oracle-allocation}
\end{equation}
The coefficient is $\tau\beta$, with the sign of $\sigma_{HL}$.
\end{theorem}

\begin{proof}
Set $A=\sigma_H^2(1-r^2)$ and $D=\sigma_H^2r^2$, which are positive under
the stated assumptions. The objective is
\begin{equation*}
 V_{\mathrm{or}}(m_1,m_2)=\frac{A}{m_1}+\frac{D}{n_L}.
\end{equation*}
It decreases as either count increases, so a minimum exhausts the budget.
The Lagrange multiplier equations under $c_Hm_1+c_Ln_L=B$ are
\begin{equation*}
 \frac{A}{m_1^2}=\lambda c_H,\qquad
 \frac{D}{n_L^2}=\lambda c_L.
\end{equation*}
Dividing the multiplier equations gives
\begin{equation*}
 \frac{n_L}{m_1}
 =\sqrt{\frac{Dc_H}{Ac_L}}
 =\frac{r}{\sqrt{1-r^2}}\sqrt{\frac{c_H}{c_L}}
 =k_{\mathrm{or}}.
\end{equation*}
The budget constraint then gives
\begin{equation*}
 m_1=\frac{B}{c_H+c_Lk_{\mathrm{or}}},
 \qquad
 n_L=k_{\mathrm{or}}m_1.
\end{equation*}
Substituting these expressions into the objective yields
\begin{equation*}
\begin{aligned}
V_{\mathrm{or}}^*(B)
&= \frac{A}{m_1}+\frac{D}{n_L}\\
&= \frac{\bigl(\sqrt{Ac_H}+\sqrt{Dc_L}\bigr)^2}{B}\\
&= \frac{\sigma_H^2}{B}
\bigl(\sqrt{(1-r^2)c_H}+r\sqrt{c_L}\bigr)^2,
\end{aligned}
\end{equation*}
which establishes \eqref{eq:oracle-allocation}.  Since $A,D>0$, the
objective is strictly convex on the positive quadrant. The stationary
point is feasible under (\ref{eq:interior-threshold}) and is therefore
the unique interior minimiser.

\end{proof}

The interior condition ensures that the optimum includes additional CCC
observations. It depends on correlation magnitude, while the coefficient
retains the covariance sign. At zero correlation the optimal coefficient
is zero. As $r$ approaches one, the residual $H-\beta L$ has little
variation. The optimal design then spends less on paired observations
and more on estimating the CCC mean. Thus the ratio $n_L/m_1$ increases
without bound in the continuous relaxation; at fixed $B$, the total CCC
count is still bounded by $B/c_L$. Feasible integer designs retain
minimum paired counts so that main-run variance can be estimated. When
the interior condition fails, a high-fidelity-only design avoids spending
resources on an unused control.

\subsection{Cost advantage and integer implementation}

An interior allocation and a statistical advantage over MC are distinct
properties. Plain high-fidelity MC has continuous-budget variance
$\sigma_H^2c_H/B$. Dividing it by the optimal interior variance gives the
equal-precision oracle speedup
\begin{equation}
 S_{\mathrm{or}}(r)
 =\frac{c_H}{\left(\sqrt{(1-r^2)c_H}+r\sqrt{c_L}\right)^2}.
\label{eq:oracle-speedup}
\end{equation}
A speedup exceeding one means lower variance at equal cost, or lower cost
for equal variance in the continuous allocation model. Put $q=c_L/c_H$.
For $0<q<1$, the improvement condition is
\begin{equation}
 S_{\mathrm{or}}(r)>1
 \quad\Longleftrightarrow\quad
 r>r_{\mathrm{gain}}:=\frac{2\sqrt q}{1+q}.
\label{eq:gain-threshold}
\end{equation}
To verify it, write the speedup inequality as
\begin{equation*}
 \sqrt{1-r^2}<1-r\sqrt q.
\end{equation*}
The right-hand side is positive for $0<q<1$ and $0<r<1$, so squaring
preserves the inequality and reduces it to $(1+q)r>2\sqrt q$.
For $q\ge1$, this two-level design offers no strict continuous-budget
advantage over high-only MC. At high correlation the limiting speedup is
\begin{equation*}
 \lim_{r\uparrow1}S_{\mathrm{or}}(r)=\frac{c_H}{c_L}.
\end{equation*}
The corresponding improvement in root mean square error at matched cost
is the square root of $S_{\mathrm{or}}$.

Actual sample counts are integers. A controlled design requires
$m_1\ge2$ and $m_2\ge2$ to estimate both variance contributions. For each
feasible integer $m_1$, assign the largest affordable total CCC count,
\begin{equation*}
 n_L=\left\lfloor\frac{B-c_Hm_1}{c_L}\right\rfloor,
 \qquad n_L-m_1\ge2.
\end{equation*}
With $m_1$ fixed, the only term in \eqref{eq:oracle-variance} that changes
with $n_L$ is $\sigma_H^2r^2/n_L$, which cannot increase when more CCC
observations are used. Thus the largest affordable CCC count is at least
as good as every smaller count for that $m_1$. Comparing these candidates
over all feasible $m_1$ therefore finds the best controlled integer
allocation. The high-only candidate
uses $\lfloor B/c_H\rfloor$ MC observations and no CCC evaluations. This
comparison enforces the budget after rounding rather than relying on the
continuous ratio alone.

The oracle calculation provides a reference for a design with known
response statistics. A practical procedure learns those statistics, spends
part of its budget on that learning, and selects a coefficient and counts
from the same information. The next section accounts for these choices
jointly by separating an independent pilot from the estimation samples.

\section{Finite-pilot estimation, variance and practical allocation}
\label{sec:pilot}

An independent pilot allows design choices to be learned before the samples
used to estimate $\mu_H$ are collected. Once the pilot is observed, the
coefficient and allocation are fixed, while fresh estimation samples retain
the response law of Section~\ref{sec:models}. Conditioning on the pilot
therefore reduces the analysis to the fixed-design calculation in
Section~\ref{sec:twolevel}; averaging over possible pilots then gives the
variance of the complete procedure.

\subsection{Independent pilot statistics}

Let $(H_i^{\mathrm p},L_i^{\mathrm p})_{i=1}^M$ be independent copies of
$(H,L)$, generated independently of all main-run observations. The
sigma-algebra containing the pilot information is
\begin{equation*}
 \mathcal P_M=\sigma\bigl((H_i^{\mathrm p},L_i^{\mathrm p})_{i=1}^M\bigr).
\end{equation*}
A quantity measurable with respect to $\mathcal P_M$ is determined by the
pilot and can be fixed before the main run. For $M\ge2$, denote the pilot
sample means by $\overline H^{\mathrm p}$ and $\overline L^{\mathrm p}$.
Their sample variances and covariance are
\begin{equation}
 s_H^2=\frac1{M-1}\sum_{i=1}^M(H_i^{\mathrm p}-\overline H^{\mathrm p})^2,
 \qquad
 s_L^2=\frac1{M-1}\sum_{i=1}^M(L_i^{\mathrm p}-\overline L^{\mathrm p})^2,
 \label{eq:pilot-variances}
\end{equation}
\begin{equation}
 s_{HL}=\frac1{M-1}\sum_{i=1}^M
 (H_i^{\mathrm p}-\overline H^{\mathrm p})(L_i^{\mathrm p}-\overline L^{\mathrm p}),
 \qquad \widehat\rho_M=\frac{s_{HL}}{s_Hs_L}.
 \label{eq:pilot-covariance}
\end{equation}
The empirical correlation is defined when both sample variances are
positive. The sample regression slope is
\begin{equation}
 \widehat\beta_M=\frac{s_{HL}}{s_L^2},\qquad s_L^2>0.
\label{eq:pilot-slope}
\end{equation}
When the empirical correlation is defined, the slope also equals
$\widehat\rho_M s_H/s_L$. All three statistics in this product depend on
the same pilot. Consequently, uncertainty in the slope concerns their
joint distribution, including the estimated response scales.

Write $\widetilde\beta_M$ for the regression slope actually selected from
the pilot, allowing a bounded modification of \eqref{eq:pilot-slope}.
The pilot also selects finite positive integer counts
$m_1=m_1(\mathcal P_M)$ and $m_2=m_2(\mathcal P_M)$. For the resulting
allocation, the control coefficient is
\begin{equation}
 \widehat\alpha_M=\tau\widetilde\beta_M,
 \qquad \tau=\frac{m_2}{m_1+m_2}.
\label{eq:pilot-alpha}
\end{equation}
The factor $\tau$ and the selected slope are generally dependent because
both use $\mathcal P_M$. The construction fixes these design choices
before drawing fresh paired observations and an independent additional
low-fidelity batch. This separation supplies the independence needed for
exact conditional analysis.

\subsection{Exact finite-pilot variance}

The fixed-design square completion \eqref{eq:quadratic-gap} applies to
each realised pilot. The next result states the resulting variance and the
moment condition needed to average it over all pilots.

\begin{proposition}[Independent-pilot identity]
\label{prop:finite-pilot}
Assume $H,L\in L^2$, $\sigma_H\sigma_L>0$, and that the pilot is independent of
infinite i.i.d. main-run paired and extra low-fidelity streams, with the
two main-run streams independent of each other. Let
$\widetilde\beta_M\in L^2$ be $\mathcal P_M$-measurable, and let
$m_1,m_2\ge1$ be finite $\mathcal P_M$-measurable integer counts. Define
$\tau$ and $\widehat\alpha_M$ by \eqref{eq:pilot-alpha} and use
\eqref{eq:twolevel-estimator} at these counts. Then
\begin{equation}
 \mathbb E[\widehat\mu_H\mid\mathcal P_M]=\mu_H
\label{eq:conditional-unbiased}
\end{equation}
and
\begin{equation}
 \Var(\widehat\mu_H\mid\mathcal P_M)
 =\frac{\sigma_H^2}{m_1}(1-\rho^2\tau)
  +\frac{\tau\sigma_L^2}{m_1}(\widetilde\beta_M-\beta)^2.
\label{eq:pilot-conditional-variance}
\end{equation}
In particular, the estimator is square-integrable and unbiased, with
\begin{equation}
 \Var(\widehat\mu_H)
 =\mathbb E_{\mathcal P_M}\left[
    \frac{\sigma_H^2}{m_1}(1-\rho^2\tau)
    +\frac{\tau\sigma_L^2}{m_1}(\widetilde\beta_M-\beta)^2
   \right].
\label{eq:pilot-unconditional-variance}
\end{equation}
\end{proposition}

\begin{proof}
Conditional on $\mathcal P_M$, the coefficient and finite sample counts
are fixed. The fresh main-run streams retain their distributions
and are independent. In particular, the paired and additional low-fidelity
means both have conditional expectation $\mu_L$. Their difference is
centred, giving \eqref{eq:conditional-unbiased}.

The same conditional independence gives \eqref{eq:variance-fixed-alpha}
with $\alpha=\tau\widetilde\beta_M$. Completing the square around
$\tau\beta$ and using
\begin{equation*}
 \frac1{m_1}+\frac1{m_2}=\frac1{m_1\tau}
\end{equation*}
gives \eqref{eq:pilot-conditional-variance}. Its right-hand side is
nonnegative and bounded above by
\begin{equation*}
 \sigma_H^2+\sigma_L^2(\widetilde\beta_M-\beta)^2,
\end{equation*}
since $1/m_1\le1$ and $0<\tau<1$. This bound has finite expectation by
$\widetilde\beta_M\in L^2$. Together with the constant conditional mean,
it gives a finite second moment of the estimator. The tower property (iterated expectation) says that first averaging over
the main-run samples at each fixed pilot and then averaging over pilots
gives the overall mean. Since the conditional mean is $\mu_H$ for every
pilot, the estimator is also unconditionally unbiased. Finally, the law of total variance
reduces to the expectation of the conditional variance, because the
conditional mean is the constant $\mu_H$, proving
\eqref{eq:pilot-unconditional-variance}.
\end{proof}

The first term in \eqref{eq:pilot-conditional-variance} is the oracle
variance at the \emph{realised} allocation. It measures the quality of the
counts selected by that pilot. The second is nonnegative and measures the
additional variance from the realised coefficient error. The allocation factor
$\tau/m_1$ and the squared slope error $(\widetilde\beta_M-\beta)^2$ both
depend on the same pilot. The coefficient-error term averages their
product across pilots: each squared error receives the weight selected
by that pilot. Multiplying the average weight by the average squared
error would generally give a different value because the two factors
can be correlated. The identity applies to nonlinear dose
responses under the stated second-moment and independence assumptions.

The slope moment condition has a practical role. A sample low-fidelity
variance can be zero or arbitrarily small, making the raw ratio in
\eqref{eq:pilot-slope} unstable and potentially non-integrable. A bounded
coefficient rule gives the required finite-sample moment directly. Its
construction and the associated allocation are specified in
Section~\ref{sec:safeguards}.

\subsection{A Gaussian regression special case}

For a Gaussian response pair, the mean squared error of the unregularised
pilot slope has an explicit expression. With fixed main-run counts this
turns the general variance identity into a closed formula.

\begin{corollary}[Gaussian pilot with fixed main-run counts]
\label{cor:gaussian-pilot}
Suppose $(H,L)$ is jointly Gaussian, $\sigma_H\sigma_L>0$, $M>3$, and the main-run
counts $m_1,m_2\ge1$ are fixed. With the independent unregularised pilot
slope $\widetilde\beta_M=\widehat\beta_M$,
\begin{equation}
 \Var(\widehat\mu_H)
 =\frac{\sigma_H^2}{m_1}
   \left[1-\rho^2\tau+\frac{\tau(1-\rho^2)}{M-3}\right].
\label{eq:gaussian-pilot}
\end{equation}
\end{corollary}

\begin{proof}
Joint Gaussianity gives the regression representation
\begin{equation*}
 H-\mu_H=\beta(L-\mu_L)+R,
\end{equation*}
where $R$ is centred, independent of $L$, and has variance
$\sigma_H^2(1-\rho^2)$. Define the pilot sum of squared centred controls by
\begin{equation*}
 S_{LL}=\sum_{i=1}^M(L_i^{\mathrm p}-\overline L^{\mathrm p})^2.
\end{equation*}
Conditional on the pilot controls, the sample slope is unbiased for
$\beta$ and has variance $\sigma_H^2(1-\rho^2)/S_{LL}$. The Gaussian
sample-variance distribution gives
\begin{equation*}
 \frac{S_{LL}}{\sigma_L^2}\sim\chi^2_{M-1},\qquad
 \mathbb E[(\chi^2_{M-1})^{-1}]=\frac1{M-3}.
\end{equation*}
The inverse moment is finite because $M>3$. Averaging the conditional slope
variance therefore gives
\begin{equation*}
 \mathbb E[(\widehat\beta_M-\beta)^2]
 =\frac{\sigma_H^2(1-\rho^2)}{\sigma_L^2(M-3)}.
\end{equation*}
This establishes the slope's second moment. Since $m_1$ and $m_2$ are
fixed, $\tau/m_1$ is deterministic, and substitution into
\eqref{eq:pilot-unconditional-variance} proves the formula.
\end{proof}

The Gaussian formula isolates coefficient learning when the allocation is
fixed and the slope is unregularised. For a bounded slope or pilot-selected
counts, Proposition~\ref{prop:finite-pilot} gives the applicable identity
with the actual coefficient and allocation retained inside the expectation.
This is particularly useful for the non-Gaussian dose-volume responses.

\subsection{A posteriori variance estimation}

An estimator of variance is needed from a single main run, after the pilot
has fixed the design. The paired residuals and additional CCC batch provide
two independent sources of information for this purpose.

\begin{proposition}[Main-run sample-variance estimator]
\label{prop:posterior-variance}
Under Proposition~\ref{prop:finite-pilot}, suppose $m_1,m_2\ge2$. With the
coefficient fixed by the pilot, define
\begin{equation*}
 Z_i=H_i-\widehat\alpha_M L_i,\qquad
 \overline Z=\frac1{m_1}\sum_{i=1}^{m_1}Z_i,\qquad
 s_Z^2=\frac1{m_1-1}\sum_{i=1}^{m_1}(Z_i-\overline Z)^2,
\end{equation*}
and
\begin{equation*}
 s_{\widetilde L}^2=\frac1{m_2-1}\sum_{j=1}^{m_2}
       (\widetilde L_j-\widetilde{\overline L}_{m_2})^2.
\end{equation*}
Then
\begin{equation}
 \widehat V=\frac{s_Z^2}{m_1}
       +\frac{\widehat\alpha_M^2s_{\widetilde L}^2}{m_2}
\label{eq:posterior-variance}
\end{equation}
satisfies
\begin{equation}
 \mathbb E[\widehat V\mid\mathcal P_M]
     =\Var(\widehat\mu_H\mid\mathcal P_M),\qquad
 \mathbb E[\widehat V]=\Var(\widehat\mu_H).
\label{eq:posterior-unbiased}
\end{equation}
\end{proposition}

\begin{proof}
Conditional on the pilot, $\widehat\alpha_M$ is fixed and the residuals
$Z_1,\ldots,Z_{m_1}$ are independent, identically distributed and
square-integrable. Their sample variance has conditional expectation
$\Var(H-\widehat\alpha_M L\mid\mathcal P_M)$. The sample variance of the
independent additional batch has conditional expectation $\sigma_L^2$.
Moreover,
\begin{equation*}
 \widehat\mu_H=\overline Z+
          \widehat\alpha_M\widetilde{\overline L}_{m_2}.
\end{equation*}
Independence of the two batches makes their conditional covariance zero,
so the estimator's conditional variance is
\begin{equation*}
 \frac{\Var(H-\widehat\alpha_M L\mid\mathcal P_M)}{m_1}
 +\frac{\widehat\alpha_M^2\sigma_L^2}{m_2}.
\end{equation*}
Replacing each population variance by its conditionally unbiased sample
variance gives \eqref{eq:posterior-variance} and the first identity in
\eqref{eq:posterior-unbiased}. Taking expectations and using the constant
conditional mean from Proposition~\ref{prop:finite-pilot} gives the
unconditional identity.
\end{proof}

The result uses the coefficient and samples actually selected. Conditional
on the pilot, each sample variance has the usual count-minus-one
denominator; the randomness of the design is accounted for when averaging
over pilots. The residual variance includes error in the learned coefficient because
the residuals use the coefficient chosen by that pilot. The two sample
variances in \eqref{eq:posterior-variance} can therefore be calculated
from the main-run observations. They estimate the variance of the
estimator actually used, without requiring the true MC/CCC variances or
correlation, or assuming Gaussian responses.

\subsection{Safeguards and practical allocation}
\label{sec:safeguards}

The moment assumption in
Proposition~\ref{prop:finite-pilot} motivates a bounded
regression rule. Choose a finite slope bound $B_\beta>0$
and a low-fidelity variance floor $\varepsilon_L>0$.
Define
\begin{equation}
 \widetilde\beta_M=
 \begin{cases}
  \operatorname{clip}_{[-B_\beta,B_\beta]}
  \left(\dfrac{s_{HL}}{s_L^2}\right),
  & s_L^2>\varepsilon_L,\\[6pt]
  0, & s_L^2\le\varepsilon_L.
 \end{cases}
 \label{eq:bounded-slope}
\end{equation}
The clipping operator restricts the regression slope to
$[-B_\beta,B_\beta]$. When the variance floor is reached,
the algorithm selects the high-fidelity-only design.
The bounded rule ensures $\widetilde\beta_M\in L^2$.
Since the pilot is independent of the estimation samples,
the resulting estimator remains unbiased.

Let $C$ be the total sampling budget after fixed setup costs. A pilot of
$M$ pairs costs $C_{\mathrm p}=M(c_H+c_L)$, leaving the main-run budget
\begin{equation}
 B=C-C_{\mathrm p}.
\label{eq:pilot-cost}
\end{equation}
To estimate both main-run variance contributions, the controlled design
requires at least two paired and two additional observations. Its minimum
total cost is therefore
\begin{equation}
 C_{\min}(M)=M(c_H+c_L)+2c_H+4c_L.
\label{eq:minimum-cost}
\end{equation}
A smaller total budget selects high-only MC before collecting a pilot.
Once a pilot is collected, its observations remain charged and are excluded
from the main averages, preserving the stipulated independence.

The allocation criterion should also use the selected, possibly clipped
slope. Substituting it into the pilot estimate of the fixed-design variance
and collecting terms gives
\begin{equation}
 \widehat V_{\mathrm{design}}(m_1,n_L)
 =\frac{s_H^2-\widehat D}{m_1}+\frac{\widehat D}{n_L},\qquad
 \widehat D=2\widetilde\beta_Ms_{HL}-\widetilde\beta_M^2s_L^2.
\label{eq:practical-design}
\end{equation}
For $s_L^2>\varepsilon_L$ and
$\widehat\beta_M\ne0$, clipping gives
$\widetilde\beta_M=t\widehat\beta_M$
for some $t\in[0,1]$. Consequently,
\begin{equation*}
 \widehat D
 =(2t-t^2)\frac{s_{HL}^2}{s_L^2}
 \le s_H^2,
\end{equation*}
where the inequality follows from
$0\le2t-t^2\le1$ and the sample
Cauchy--Schwarz inequality. Moreover,
$\widehat D\ge0$. If the control is disabled
or the sample covariance vanishes, then
$\widehat D=0$. Thus
\begin{equation*}
 0\le\widehat D\le s_H^2.
\end{equation*}
When clipping is inactive,
$\widehat D=\widehat\rho_M^2s_H^2$.
The integer allocation minimises
\eqref{eq:practical-design} over the feasible
controlled designs and compares the result
with high-fidelity-only sampling.

On a high-only branch, let $n\ge2$ be the number of fresh MC observations
funded by the remaining budget. The estimate and variance estimate are
\begin{equation*}
 \widehat\mu_H=\overline H_n,\qquad
 \widehat V=\frac{s_{H,\mathrm{main}}^2}{n},\qquad
 s_{H,\mathrm{main}}^2=\frac1{n-1}\sum_{i=1}^n(H_i-\overline H_n)^2.
\end{equation*}
If a pilot has been collected, its information fixes this branch and count;
conditional on that information, the fresh observations remain independent
copies of $H$. Conditional unbiasedness and the sample-variance identity
therefore hold on the high-only branch as well. Each branch has the same
conditional target mean, so averaging over the pilot-selected branches
preserves unconditional unbiasedness and variance estimation. Admissible
budgets fund at least two high-fidelity observations.

The design comparison predicts efficiency from estimated moments. A small
pilot can overestimate weak correlation and select a design with greater
variance than high-only MC. Unbiasedness is preserved by the construction;
realised efficiency depends on the selected coefficient, allocation and
charged pilot expenditure.

\subsection{MC tally noise and effective correlation}

The correlation available to the estimator is that of the engine outputs
actually sampled. To see how finite-history variation affects it, write
the high-fidelity scalar response as its conditional mean plus a residual:
\begin{equation}
 H=h_N(\Theta)+\varepsilon,\qquad
 \mathbb E[\varepsilon\mid\Theta]=0,
 \qquad h_N(\Theta)=\mathbb E[H\mid\Theta].
\label{eq:scalar-tally-noise}
\end{equation}
Because $L$ is a function of $\Theta$, the residual is uncorrelated with
$L$. Conditional expectation and the law of total variance give
\begin{equation*}
 \Cov(H,L)=\Cov(h_N(\Theta),L),\qquad
 \Var(H)=\Var(h_N(\Theta))+\mathbb E[\Var(H\mid\Theta)].
\end{equation*}
Thus tally variation increases the high-fidelity variance while preserving
the covariance with the deterministic response. When both correlations
are defined, this implies
\begin{equation}
 \Corr(H,L)^2
 =\Corr(h_N(\Theta),L)^2
  \frac{\Var(h_N(\Theta))}
       {\Var(h_N(\Theta))+\mathbb E[\Var(H\mid\Theta)]}.
\label{eq:correlation-tally}
\end{equation}
The attenuation factor measures the fraction of high-fidelity response
variance attributable to variation of its conditional mean. An allocation
for finite-history outputs uses their attenuated correlation. A
correlation corrected for tally variation instead describes association
with $h_N(\Theta)$. For nonlinear functionals, the distinction between that
conditional mean and the functional of the mean dose field is controlled
by \eqref{eq:tally-functional-bound}.

The numerical investigation examines these predictions through the
response laws induced by the clinical calculations: variance reduction
from cross-engine correlation, expenditure on pilot learning,
sensitivity to the joint response structure, and calibration of the
reported variance.  For response and interpolant sampling, the
law is conditional on the available fields, so its own response-model
correlation determines the allocation. Controlled distributions then
isolate coefficient learning and correlation attenuation from the
clinical response geometry.

\FloatBarrier

\section{Numerical investigation}
\label{sec:experiments}

\subsection{Clinical plans and RayStation dose calculations}
\label{sec:clinical-data}

\begin{figure}[htbp]
\centering
\begin{subfigure}[t]{0.48\textwidth}
\centering
\includegraphics[width=\linewidth]{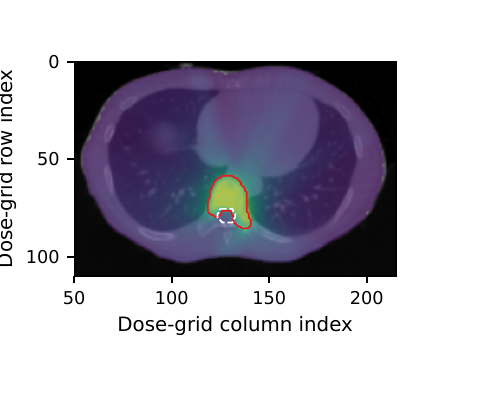}
\caption{MC dose, more conformal.}
\label{fig:plans-a}
\end{subfigure}
\hfill
\begin{subfigure}[t]{0.48\textwidth}
\centering
\includegraphics[width=\linewidth]{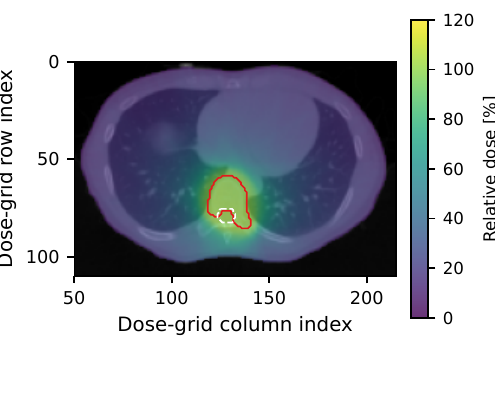}
\caption{MC dose, less conformal.}
\label{fig:plans-b}
\end{subfigure}
\par\medskip
\begin{subfigure}[t]{0.48\textwidth}
\centering
\includegraphics[width=\linewidth]{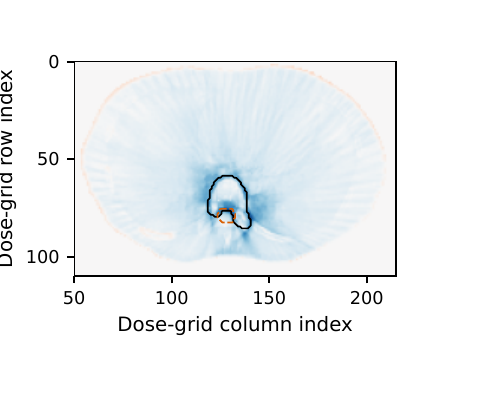}
\caption{CCC minus MC, more conformal.}
\label{fig:plans-c}
\end{subfigure}
\hfill
\begin{subfigure}[t]{0.48\textwidth}
\centering
\includegraphics[width=\linewidth]{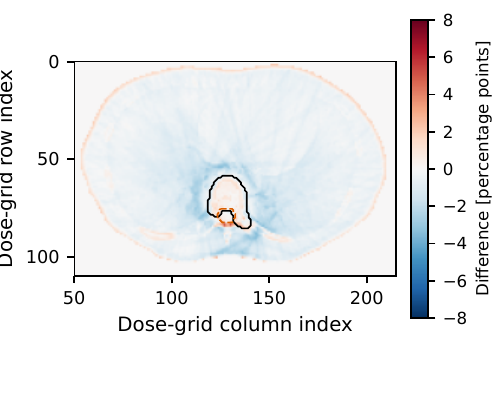}
\caption{CCC minus MC, less conformal.}
\label{fig:plans-d}
\end{subfigure}
\caption{Dose-field context for the two plans at assigned zero offset. Each plan is normalised by its own MC target-slice median; engine differences are percentage points on the same scale. The two plans share a colour scale within each row. Solid contours outline the target and dashed contours the spinal-cord PRV. Spatial axes are array indices.}
\label{fig:plans}
\end{figure}

We investigate the estimation of expected MC dose functionals under
aperture perturbations, using CCC calculations as lower-cost
statistical controls.  Two clinical photon plans describe irradiation
of a vertebral target next to a spinal-cord PRV. The labels more and
less conformal refer to the spatial confinement of high dose around
the target. The first has a steeper fall-off, while the second exposes
a broader region (Figure~\ref{fig:plans}). These examples contrast
strong and weak amplitudes of response to the same aperture
perturbation.

The geometry contains two beam sequences, labelled clockwise and
anticlockwise, each with 46 segments and two banks of 60 multileaf
collimator (MLC) leaves. Both MC and CCC dose algorithms were executed
in RayStation, producing 31 paired fields per plan on a common
$187\times142\times265$ voxel array. The analysis uses single-fraction
Gy, converting the exported cGy values by a factor of 0.01
\citep{raystation2023bifu}. The target and PRV contain 5664 and 3160
weighted voxel entries. Mean target dose and $D_{95\%}$ use relative
ROI-volume weights. For the absolute volume in PRV $D_{1\mathrm{cc}}$,
let $w_j$ be the exported relative weights and convert them to
physical intersection volumes $\nu_j$ using
\begin{equation*}
 \nu_j=v_{\rm vox}\frac{w_j}{\max_k w_k},\qquad
 v_{\rm vox}=(0.1171875)^2\times0.2\ \mathrm{cm}^3.
\end{equation*}
The calibration treats the maximum-weight plateau as the full-voxel
reference. It includes every interior entry whose 26 adjacent grid
cells also belong to the PRV; the resulting PRV volume is 6.1828
cm$^3$.  The exact weighted thresholds of Section~\ref{sec:models} are
evaluated on each field before constructing a scalar response model.

The prescribed MC statistical uncertainty was $0.1\%$, the lowest
available setting in the RayStation configuration used. This setting expresses
the standard deviation of voxel dose as a percentage of the maximum dose,
averaged over voxels receiving more than $50\%$ of that maximum
\citep{Spenkelink2024}. Calculations used
this uncertainty-controlled stopping criterion rather than an
author-selected fixed history count. Repeating an unchanged-plan
calculation returned identical dose fields, consistent with deterministic
internal seeding; the exact seed mechanism was not established, and no
documented means of changing it was identified.

The measured RayStation evaluation times, using the
prescribed MC statistical uncertainty, give an average
high-to-low-fidelity cost ratio of $31.25$. We therefore
set $c_H=1$ and $c_L=0.032$, expressing the sampling
budget in MC-evaluation equivalents. These costs are
assigned to draws from the scalar-response laws
defined below. The repeated estimator experiments
sample these laws rather than executing further
dose-engine calculations.

\subsection{Scalar response models and uncertainty laws}
\label{sec:global-model}

For each plan and functional, write $h_i=\mathcal F(D_{\rm MC,i})$ and
$\ell_i=\mathcal F(D_{\rm CCC,i})$, $i=1,\ldots,J$, with $J=31$.
Let $I$ be a discrete random index, uniformly distributed over
$\{1,\ldots,J\}$, selecting one of the $J$ paired RayStation
calculations. The \emph{discrete response benchmark} defines
$H_{\rm disc}=h_I$ and $L_{\rm disc}=\ell_I$. Write $\mu_{L,\rm disc}=\mathbb E[L_{\rm disc}]$. The exact high-fidelity
mean and cross-engine covariance are
\begin{equation}
 \mu_{H,\rm disc}=\frac1J\sum_{i=1}^{J}h_i,\qquad
 \sigma_{HL,\rm disc}=\frac1J\sum_{i=1}^{J}
 (h_i-\mu_{H,\rm disc})(\ell_i-\mu_{L,\rm disc}).
 \label{eq:discrete-reference}
\end{equation}
Replacing $h_i$ by $\ell_i$ gives the low-fidelity mean; replacing the
centred product by a squared centred response gives either variance.
Every sampled response is a RayStation scalar output. Indices are
drawn independently with replacement; each paired draw uses the same
index for both engines, and the pilot and additional CCC batch use
fresh draws from the same law.

The \emph{continuous scalar-response benchmark} uses a global MLC offset
$p$ in millimetres. At each segment, express the opposing bank coordinates
$(a,b)$ in the same units and apply
\begin{equation*}
 (a,b)\longmapsto(a+p,b-p),\qquad
 b-p\leftarrow\max\{b-p,a+p+5\,\mathrm{mm}\}.
\end{equation*}
The second operation enforces the minimum opposing leaf-tip separation
of 5 mm required by the MLC geometry. Positive offsets close the
aperture wherever the gap constraint is inactive. The acquisition
script specifies 31 equally spaced offsets from $-3$ to $3$
mm. Following the acquisition script, we associate the $i$th paired
calculation with the aperture offset $p_i=-3+0.2(i-1)\,\mathrm{mm}$,
for $i=1,\ldots,31$. 
The piecewise-linear interpolants $H_{\rm lin}$ and
$L_{\rm lin}$ are defined by
\begin{equation*}
 H_{\rm lin}(p_i)=h_i,\qquad
 L_{\rm lin}(p_i)=\ell_i,
 \qquad i=1,\ldots,J,
\end{equation*}
and linear interpolation between successive knots.
For $P\sim\mathsf{Unif}[-3,3]$, the continuous
response law is
$(H_{\rm lin}(P),L_{\rm lin}(P))$.
Its exact MC expectation is
\begin{equation}
 \mu_{H,\rm lin}=\frac1{p_J-p_1}\sum_{i=1}^{J-1}
       \frac{h_i+h_{i+1}}2(p_{i+1}-p_i).
 \label{eq:exact-linear-reference}
\end{equation}
The CCC mean is analogous. Integrating the centred squared interpolants
and their product gives exact variances and covariance, since each
segment integrand is quadratic. All moments and correlations in the
estimator analysis refer to the particular law being sampled; the two laws
generally have different means and covariance structures.

The global perturbation is a controlled systematic opening or closing of
the aperture: $p$ displaces each opposing bank coordinate, so the width
$b-a$ changes by $-2p$ before minimum-gap enforcement, a magnitude of
$2|p|$. The machine MLC positional tolerance is 1 mm. The
$\pm3$ mm interval deliberately extends beyond this tolerance to examine
dose-response sensitivity over a wider range. Its uniform law assigns
equal weight to offsets within a simple bounded model and is not inferred
from observed machine-error frequencies.

\begin{figure}[tbp]
\centering
{\footnotesize \plotkey{mcblue}{MC}\quad\plotkey{cccgrey}{CCC}}\par\smallskip
\begin{subfigure}[t]{0.48\textwidth}
\centering
\includegraphics[width=\linewidth]{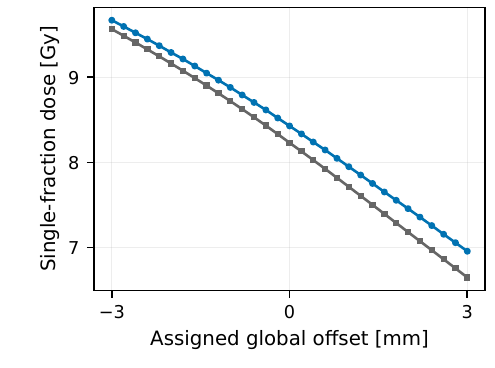}
\caption{Mean target dose, more conformal.}
\label{fig:responses-a}
\end{subfigure}
\hfill
\begin{subfigure}[t]{0.48\textwidth}
\centering
\includegraphics[width=\linewidth]{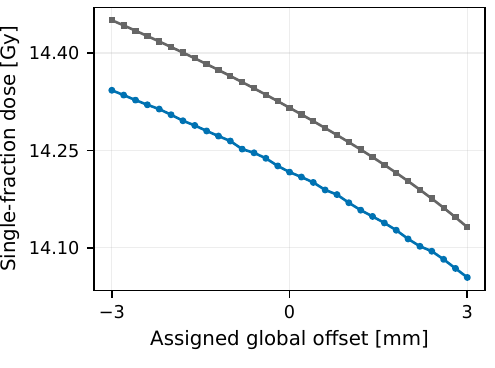}
\caption{Mean target dose, less conformal.}
\label{fig:responses-b}
\end{subfigure}
\par\medskip
\begin{subfigure}[t]{0.48\textwidth}
\centering
\includegraphics[width=\linewidth]{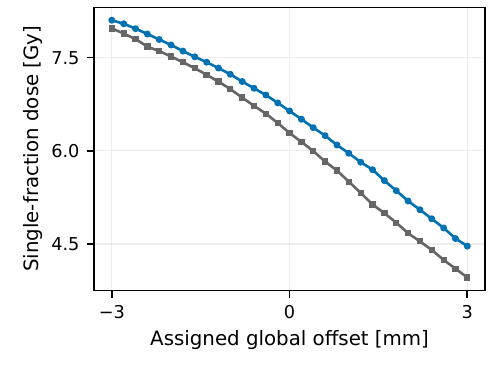}
\caption{Target $D_{95\%}$, more conformal.}
\label{fig:responses-c}
\end{subfigure}
\hfill
\begin{subfigure}[t]{0.48\textwidth}
\centering
\includegraphics[width=\linewidth]{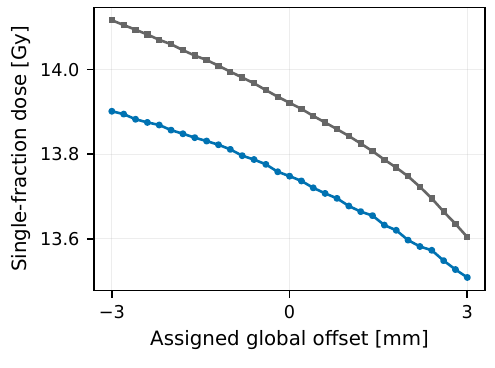}
\caption{Target $D_{95\%}$, less conformal.}
\label{fig:responses-d}
\end{subfigure}
\par\medskip
\begin{subfigure}[t]{0.48\textwidth}
\centering
\includegraphics[width=\linewidth]{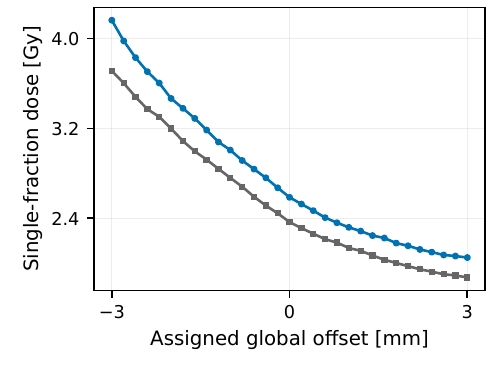}
\caption{PRV $D_{1\mathrm{cc}}$, more conformal.}
\label{fig:responses-e}
\end{subfigure}
\hfill
\begin{subfigure}[t]{0.48\textwidth}
\centering
\includegraphics[width=\linewidth]{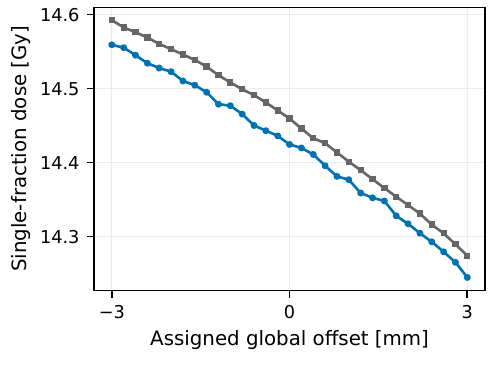}
\caption{PRV $D_{1\mathrm{cc}}$, less conformal.}
\label{fig:responses-f}
\end{subfigure}
\caption{Paired single-fraction responses at 31 assigned offsets. Points are functionals of the RayStation fields; lines define the scalar interpolants under the uniform offset law. The panels resolve each response on its own dose scale; close tracking of fluctuations coexists with different engine means.}
\label{fig:target-responses}
\end{figure}

The discrete and interpolated response laws provide
exactly computable reference moments through finite
summation and piecewise-polynomial integration,
respectively. These reference quantities are used to
assess estimation accuracy and are excluded from
the estimator itself. The pilot and main-run observations
are sampled independently under the selected response
law, with the calculated dose fields and their MC tally
realisations held fixed.

Figure~\ref{fig:target-responses} shows that MC and CCC
responses follow closely related trends as the aperture
offset varies, despite systematic differences in their
predicted dose levels. The more-conformal plan exhibits
greater response variation, particularly for the nonlinear
dose-volume measures. The statistical advantage of CCC
therefore comes from its ability to track fluctuations
in the MC response rather than reproduce its mean.

\subsection{Multifidelity expectation-estimation performance}
\label{sec:clinical-results}

The principal comparison asks whether the multifidelity (MF) design turns
cross-engine correlation into error reduction after coefficient learning
and pilot expenditure. For the measured-average ratio $c_H/c_L=31.25$,
the interior and improvement thresholds in Section~\ref{sec:twolevel} are
$r_{\mathrm{int}}=0.1761$ and $r_{\mathrm{gain}}=0.3467$. The population
correlations of these clinical responses exceed both thresholds. The
experiments test how much of that oracle opportunity is realised by the
complete piloted procedure. Both laws use
$M=10$, the safeguards of Section~\ref{sec:safeguards}, and budgets
$C=5$, $10$, $20$, $50$, $100$, $200$ and $500$, with 5000 independent
repetitions per case and budget. Pilot observations are excluded from the
main averages and fully charged. Budgets five and ten select the pre-pilot
high-only fallback. The MC-only and CCC-only means use the same full budget,
with $\lfloor C/c_H\rfloor$ and $\lfloor C/c_L\rfloor$ observations.
Each method has an independent repetition stream; paired main-run and
additional CCC observations are independent of the pilot and each other.

\begin{figure}[htbp]
\centering
{\footnotesize \plotkey{mcblue}{MC-only}\quad\plotkey{cccgrey}{CCC-only}\quad\plotkey{mforange}{Multifidelity}}\par\smallskip
\begin{subfigure}[t]{0.48\textwidth}
\centering
\includegraphics[width=\linewidth]{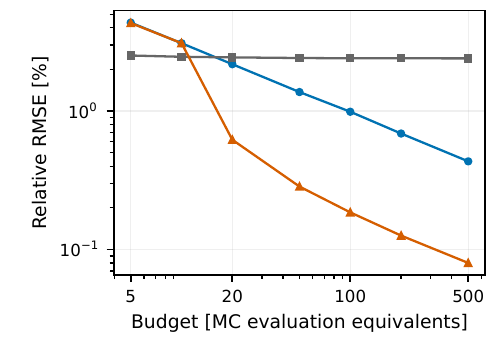}
\caption{Mean, more conformal.}
\label{fig:performance-0}
\end{subfigure}
\hfill
\begin{subfigure}[t]{0.48\textwidth}
\centering
\includegraphics[width=\linewidth]{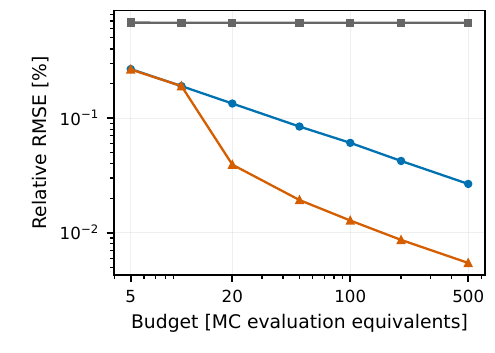}
\caption{Mean, less conformal.}
\label{fig:performance-1}
\end{subfigure}
\par\medskip
\begin{subfigure}[t]{0.48\textwidth}
\centering
\includegraphics[width=\linewidth]{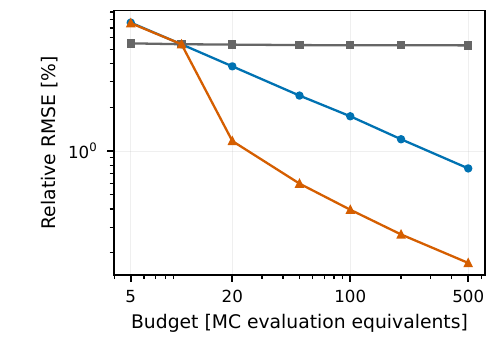}
\caption{$D_{95\%}$, more conformal.}
\label{fig:performance-2}
\end{subfigure}
\hfill
\begin{subfigure}[t]{0.48\textwidth}
\centering
\includegraphics[width=\linewidth]{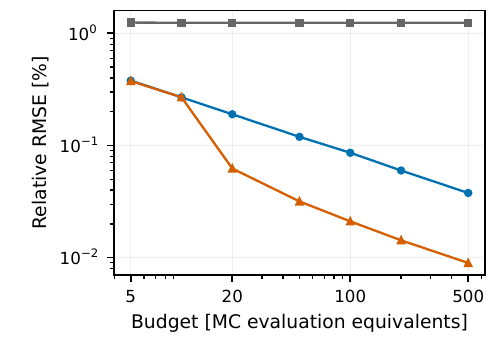}
\caption{$D_{95\%}$, less conformal.}
\label{fig:performance-3}
\end{subfigure}
\par\medskip
\begin{subfigure}[t]{0.48\textwidth}
\centering
\includegraphics[width=\linewidth]{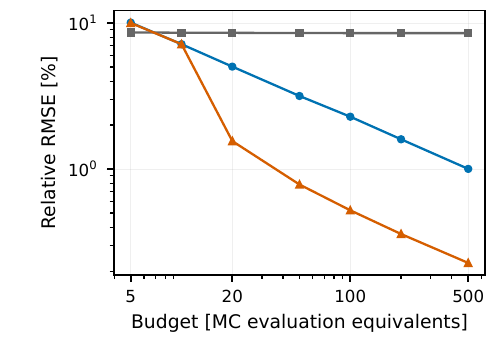}
\caption{$D_{1\mathrm{cc}}$, more conformal.}
\label{fig:performance-4}
\end{subfigure}
\hfill
\begin{subfigure}[t]{0.48\textwidth}
\centering
\includegraphics[width=\linewidth]{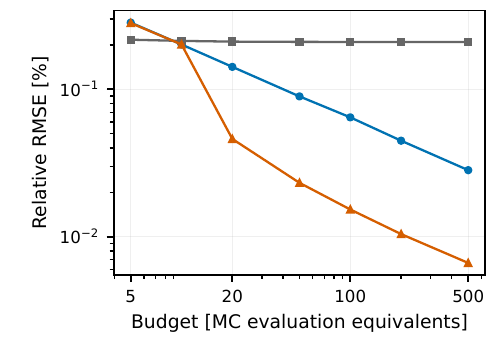}
\caption{$D_{1\mathrm{cc}}$, less conformal.}
\label{fig:performance-5}
\end{subfigure}
\caption{Response discrete performance at equal cost-equivalent budgets. Every sampled response is a RayStation scalar output. Each point uses 5000 repetitions and the exact discrete MC mean; multifidelity charges ten pilot pairs when feasible. CCC-only error is evaluated against the MC target and therefore includes engine mean discrepancy.}
\label{fig:clinical-rmse}
\end{figure}

For $R$ repetitions and the exact MC expectation of the chosen law, define
\begin{equation}
 \operatorname{RMSE}=\left\{\frac1R\sum_{b=1}^R
       (\widehat\mu_H^{(b)}-\mu_H)^2\right\}^{1/2},\qquad
 \operatorname{rRMSE}=100\,\frac{\operatorname{RMSE}}{|\mu_H|}.
 \label{eq:relative-rmse}
\end{equation}
The gain is MC-only RMSE divided by multifidelity RMSE. Its pointwise
95\% intervals use 2000 bootstrap resamples of the independent method
repetitions separately, holding the exact reference fixed
\citep{efron1979bootstrap}. Tables~\ref{tab:discrete-performance}
and~\ref{tab:continuous-performance} give the absolute errors and full
principal-budget comparisons. Figure~\ref{fig:clinical-rmse} shows the
discrete budget dependence.

\begin{table}[htbp]
\centering
\small
\setlength{\tabcolsep}{3.5pt}
\begin{tabular}{llrrrrrr}
\toprule
Plan & Functional & $\mu_H$ [Gy] & $\rho$ & \shortstack{MC RMSE\\{}[Gy]} & \shortstack{MF RMSE\\{}[Gy]} & Gain [95\% interval] & $(m_1,m_2)$ \\
\midrule
More & Mean & 8.38712 & 0.999998 & 0.08285 & 0.01555 & 5.33 [5.18, 5.48] & (2,2738) \\
More & $D_{95\%}$ & 6.50040 & 0.999441 & 0.11264 & 0.02570 & 4.38 [4.26, 4.50] & (12,2415) \\
More & $D_{1\mathrm{cc}}$ & 2.77574 & 0.999466 & 0.06340 & 0.01449 & 4.37 [4.25, 4.51] & (11,2447) \\
Less & Mean & 14.21156 & 0.999808 & 0.00864 & 0.00182 & 4.76 [4.62, 4.89] & (8,2544) \\
Less & $D_{95\%}$ & 13.73376 & 0.998973 & 0.01183 & 0.00290 & 4.08 [3.98, 4.20] & (16,2286) \\
Less & $D_{1\mathrm{cc}}$ & 14.41940 & 0.998930 & 0.00931 & 0.00221 & 4.22 [4.10, 4.33] & (18,2222) \\
\bottomrule
\end{tabular}
\caption{Discrete response benchmark at $C=100$, with 5000 repetitions and a charged ten-pair pilot. The exact MC expectation $\mu_H$ and population correlation $\rho$ use the stated law; displayed values are rounded. RMSEs are in Gy. Gain is MC-only RMSE divided by multifidelity RMSE, with a pointwise 95\% independent-repetition bootstrap interval (2000 resamples). Counts are median paired and additional CCC observations. More and Less denote the two conformality examples.}
\label{tab:discrete-performance}
\end{table}
\begin{table}[htbp]
\centering
\small
\setlength{\tabcolsep}{3.5pt}
\begin{tabular}{llrrrrrr}
\toprule
Plan & Functional & $\mu_H$ [Gy] & $\rho$ & \shortstack{MC RMSE\\{}[Gy]} & \shortstack{MF RMSE\\{}[Gy]} & Gain [95\% interval] & $(m_1,m_2)$ \\
\midrule
More & Mean & 8.38956 & 0.999998 & 0.07958 & 0.01521 & 5.23 [5.08, 5.38] & (2,2738) \\
More & $D_{95\%}$ & 6.50766 & 0.999468 & 0.10826 & 0.02478 & 4.37 [4.25, 4.49] & (12,2415) \\
More & $D_{1\mathrm{cc}}$ & 2.76469 & 0.999636 & 0.06053 & 0.01349 & 4.49 [4.36, 4.62] & (9,2512) \\
Less & Mean & 14.21200 & 0.999834 & 0.00827 & 0.00175 & 4.74 [4.61, 4.87] & (8,2544) \\
Less & $D_{95\%}$ & 13.73472 & 0.999112 & 0.01132 & 0.00271 & 4.18 [4.07, 4.30] & (15,2318) \\
Less & $D_{1\mathrm{cc}}$ & 14.41999 & 0.999114 & 0.00889 & 0.00213 & 4.17 [4.06, 4.29] & (16,2286) \\
\bottomrule
\end{tabular}
\caption{Continuous scalar-response benchmark at $C=100$, with 5000 repetitions and a charged ten-pair pilot. The exact MC expectation $\mu_H$ and population correlation $\rho$ use the stated law; displayed values are rounded. RMSEs are in Gy. Gain is MC-only RMSE divided by multifidelity RMSE, with a pointwise 95\% independent-repetition bootstrap interval (2000 resamples). Counts are median paired and additional CCC observations. More and Less denote the two conformality examples.}
\label{tab:continuous-performance}
\end{table}

Tables~\ref{tab:discrete-performance}
and~\ref{tab:continuous-performance} show substantial variance
reduction across all six clinical responses.  The gains are comparable
under the discrete and continuous laws, indicating that interpolation
preserves the cross-engine relationship responsible for efficient
estimation. The two laws nevertheless define different reference
expectations, each of which is used when evaluating estimation error.

Figure~\ref{fig:clinical-rmse} shows how this advantage develops with
the sampling budget. At small budgets, pilot expenditure favours
high-fidelity-only sampling.  Once a controlled allocation is
affordable, the multifidelity estimator achieves a faster reduction in
RMSE. The CCC-only estimator instead approaches its own expectation,
producing an error plateau relative to the MC target. The additional
CCC stream in \eqref{eq:twolevel-estimator} estimates the centring
mean and removes this systematic discrepancy.

The absolute errors in Tables~\ref{tab:discrete-performance}
and~\ref{tab:continuous-performance} also distinguish the clinical
functionals. Mean target dose averages variation across the target,
while coverage and hottest-volume doses depend on dose ordering.  The
greater response variation of the more-conformal plan consequently
produces larger estimation errors in Gy, even though the relative
efficiency gains are comparable across the two plans.

\subsection{Interpolation and computational-cost robustness}
\label{sec:robustness}

\begin{figure}[tbp]
\centering
\begin{subfigure}[t]{0.48\textwidth}
\centering
\includegraphics[width=\linewidth]{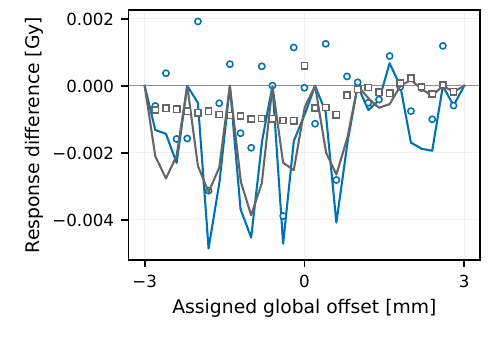}
\caption{Mean, more conformal.}
\end{subfigure}
\hfill
\begin{subfigure}[t]{0.48\textwidth}
\centering
\includegraphics[width=\linewidth]{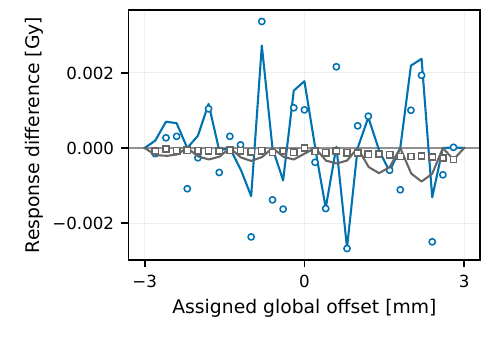}
\caption{Mean, less conformal.}
\end{subfigure}
\par\medskip
\begin{subfigure}[t]{0.48\textwidth}
\centering
\includegraphics[width=\linewidth]{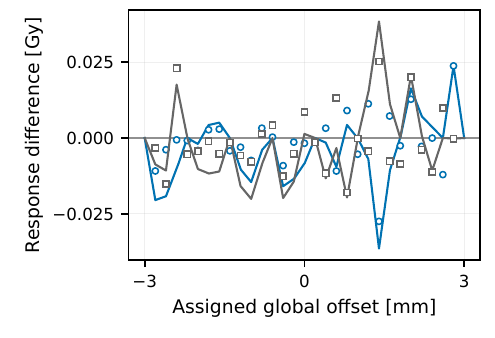}
\caption{$D_{95\%}$, more conformal.}
\end{subfigure}
\hfill
\begin{subfigure}[t]{0.48\textwidth}
\centering
\includegraphics[width=\linewidth]{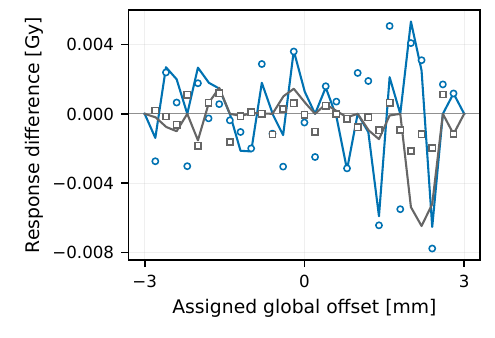}
\caption{$D_{95\%}$, less conformal.}
\end{subfigure}
\par\medskip
\begin{subfigure}[t]{0.48\textwidth}
\centering
\includegraphics[width=\linewidth]{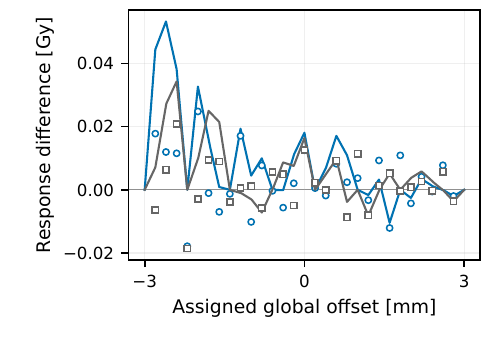}
\caption{$D_{1\mathrm{cc}}$, more conformal.}
\end{subfigure}
\hfill
\begin{subfigure}[t]{0.48\textwidth}
\centering
\includegraphics[width=\linewidth]{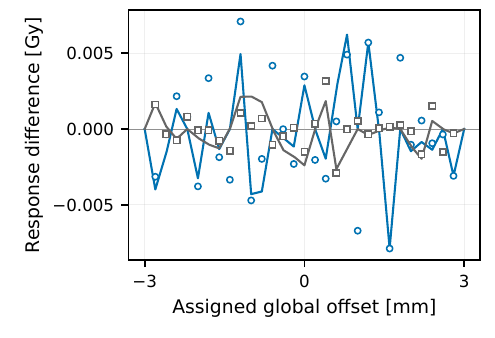}
\caption{$D_{1\mathrm{cc}}$, less conformal.}
\end{subfigure}
\caption{Interpolation accuracy and response-grid sensitivity for all six clinical cases. Open markers are leave-one-interior-knot-out prediction errors (29 per engine); lines are the nine-knot response minus the full 31-knot interpolant. Blue circles/lines: MC; grey squares/lines: CCC. Each panel uses its own Gy scale.}
\label{fig:interpolation-robustness}
\end{figure}

We assess interpolation accuracy by omitting each
interior aperture offset in turn and predicting its
response from the remaining knots. The resulting
leave-one-out errors are shown in
Figure~\ref{fig:interpolation-robustness}, together with
the differences between the nine-knot and full
31-knot interpolants. Mean-dose responses are
predicted accurately throughout the perturbation
range, while the nonlinear dose-volume measures
exhibit larger local discrepancies, particularly
for the more-conformal plan. These differences
reflect the stronger curvature and changing
dose ordering of the corresponding responses.

For the response-grid study, we construct reduced
interpolants from subsets of the 31 aperture offsets.
The 16-knot model retains
$p_1,p_3,\ldots,p_{31}$, while the nine-knot model
retains
$p_1,p_5,p_9,p_{13},p_{17},p_{21},p_{25},p_{29},p_{31}$.
Both engines use the same retained offsets.
The response laws and their reference moments
are recomputed for each reduced grid.

Table~\ref{tab:grid-robustness} shows that reducing
the number of interpolation knots has a modest effect
on the reference moments and preserves the main
multifidelity efficiency gains. The more-conformal
PRV response exhibits the largest change in its
reference expectation, consistent with its stronger
nonlinear dependence on aperture offset.

Sampling error relative to a reduced model's own
expectation and error relative to the 31-knot
expectation describe different quantities. The latter
also includes the discrepancy introduced by
response-grid reduction. This distinction separates
the statistical accuracy of the estimator from
the accuracy of the scalar-response representation.

\begin{table}[htbp]
\centering
\small
\setlength{\tabcolsep}{3.5pt}
\begin{tabular}{rrrrrr}
\toprule
Knots & \shortstack{Max. MC mean\\shift [Gy]} & \shortstack{Max. variance\\change [\%]} & \shortstack{Max. covariance\\change [\%]} & $10^4\max|\Delta\rho|$ & RMSE gain \\
\midrule
16 & 0.00191 & 1.17 & 0.77 & 3.45 & 4.24--5.23 \\
9 & 0.00914 & 3.31 & 2.58 & 2.47 & 4.24--5.23 \\
\bottomrule
\end{tabular}
\caption{Response-grid reduction relative to the 31-knot continuous model. Maxima are over the six plan--functional cases, with variance additionally maximised over both engines. Variance and covariance changes are relative percentages. Gains use each reduced model\textquotesingle s own exact expectation, 5000 repetitions and $C=100$.}
\label{tab:grid-robustness}
\end{table}

To examine sensitivity to the perturbation range, denote the existing law
by $P_3\sim\mathsf{Unif}[-3,3]$ and restrict the same scalar interpolants
to $P_1\sim\mathsf{Unif}[-1,1]$, using the 11 existing knots in this
interval. Exact piecewise-polynomial integration gives each law's own
means, variances, covariance and correlation. Table~\ref{tab:restricted-interval}
compares the results with 5000 new independent repetitions of the
same safeguarded, independently piloted estimator and MC-only baseline at
$C=100$; the pilot charge, integer allocation and high-only fallback are
unchanged. Each law uses its own exact MC expectation as the RMSE reference.

\begin{table}[htbp]
\centering
\small
\setlength{\tabcolsep}{3.5pt}
\begin{tabular}{llrrrrrr}
\toprule
Plan & Functional & \shortstack{$\rho$\\$\pm3$ mm} & \shortstack{$\rho$\\$\pm1$ mm} & \shortstack{Gain\\$\pm3$ mm} & \shortstack{Gain [95\% interval]\\$\pm1$ mm} & \shortstack{MC/MF RMSE [Gy]\\$\pm1$ mm} & \shortstack{$(m_1,m_2)$\\$\pm1$ mm} \\
\midrule
More & Mean & 0.999998 & 0.999996 & 5.23 & 4.98 [4.84, 5.12] & 0.02638/0.00529 & (2,2738) \\
More & $D_{95\%}$ & 0.999468 & 0.999870 & 4.37 & 4.71 [4.58, 4.84] & 0.03665/0.00778 & (7,2576) \\
More & $D_{1\mathrm{cc}}$ & 0.999636 & 0.998958 & 4.49 & 4.13 [4.02, 4.24] & 0.02031/0.00492 & (17,2254) \\
Less & Mean & 0.999834 & 0.999331 & 4.74 & 4.29 [4.17, 4.42] & 0.00263/0.00061 & (14,2351) \\
Less & $D_{95\%}$ & 0.999112 & 0.999554 & 4.18 & 4.40 [4.28, 4.53] & 0.00375/0.00085 & (12,2415) \\
Less & $D_{1\mathrm{cc}}$ & 0.999114 & 0.991514 & 4.17 & 2.95 [2.87, 3.03] & 0.00282/0.00096 & (37,1609) \\
\bottomrule
\end{tabular}
\caption{Restriction of the continuous law to $\pm1$ mm using 11 existing knots. Both laws use $C=100$, $M=10$, $c_H=1$, $c_L=0.032$ and 5000 repetitions, with each estimator evaluated against its own exact MC expectation. Gain is MC-only RMSE divided by multifidelity RMSE; brackets give pointwise 95\% independent-repetition bootstrap intervals from 2000 resamples for the new law. The final two columns give absolute MC/MF RMSEs and median paired/additional CCC counts under $\pm1$ mm. Full-range values reproduce Table~\ref{tab:continuous-performance}.}
\label{tab:restricted-interval}
\end{table}

Restricting the aperture offsets to $\pm1$ mm
reduces response variability and the absolute
estimation errors for both methods, as shown in
Table~\ref{tab:restricted-interval}. The multifidelity
advantage persists throughout the narrower
perturbation range, although its magnitude varies
between functionals.

The less-conformal PRV hot-spot response provides
the clearest example. Its weaker cross-engine
correlation under the narrower law leads to an
allocation with more paired MC observations and
fewer additional CCC evaluations. The relative
efficiency gain is consequently smaller, even
though the absolute multifidelity RMSE improves.
Relative efficiency and absolute estimation
precision therefore need not change in the same
direction.

\begin{figure}[tbp]
\centering
\begin{subfigure}[t]{0.48\textwidth}
\centering
\includegraphics[width=\linewidth]{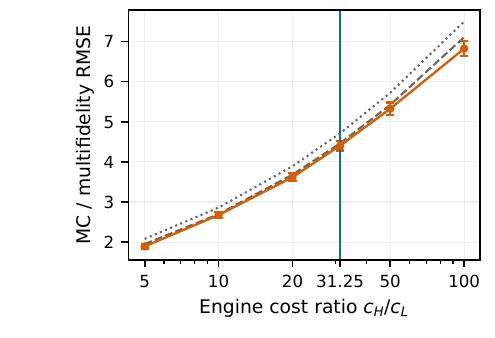}
\caption{Target coverage, more conformal.}
\end{subfigure}
\hfill
\begin{subfigure}[t]{0.48\textwidth}
\centering
\includegraphics[width=\linewidth]{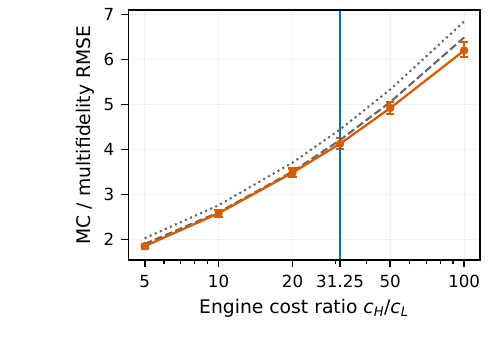}
\caption{PRV hot-spot dose, less conformal.}
\end{subfigure}
\caption{Cost sensitivity of the discrete benchmark at total budget 100. Orange: achieved gain with pointwise 95\% independent-repetition bootstrap intervals. Grey dotted: continuous-allocation population oracle; grey dashed: best integer oracle after charging ten pilot pairs. The blue vertical line marks the measured ratio 31.25; other ratios are hypothetical. Each condition uses 5000 repetitions.}
\label{fig:cost-sensitivity}
\end{figure}

Figure~\ref{fig:cost-sensitivity} examines the
dependence of multifidelity efficiency on relative
engine cost for the more-conformal coverage and
less-conformal PRV responses. The measured cost
ratio is used as the reference, with alternative
ratios defining sensitivity scenarios. Each scenario
recomputes the affordable integer allocation and
pilot expenditure.

The achieved gains increase as CCC evaluations
become less expensive relative to MC. They follow
the qualitative behaviour of the population oracle,
while the differences reflect the charged pilot,
integer sampling constraints and learned allocation.

\subsection{Pilot allocation and uncertainty estimation}
\label{sec:clinical-pilot}

The pilot-size comparison examines the balance between learning a useful
design and retaining resources for estimation. It uses continuous
more-conformal target coverage with $M=4$, $10$ and $100$, keeping the
same budgets and 5000 repetitions.

Figure~\ref{fig:pilot-rmse} illustrates the balance
between pilot information and the budget available
for estimation. At smaller budgets, a short pilot
preserves more resources for the main run. As the
budget increases, improved coefficient and
allocation estimates can justify greater pilot
expenditure. The largest pilot is not uniformly
preferable, since its additional information must
compensate for the reduction in main-run samples.
When the requested pilot cannot be funded, the
algorithm selects high-fidelity-only sampling
before collecting pilot observations.

The finite-pilot identity
\eqref{eq:pilot-unconditional-variance} separates
the effects of pilot expenditure, integer
allocation, allocation learning and coefficient
estimation. Table~\ref{tab:variance-attribution}
summarises their contributions for the continuous
clinical benchmarks. Pilot expenditure accounts
for a substantial part of the difference between
the full-budget oracle and the implemented
estimator. Integer rounding and allocation
selection introduce smaller losses, while
coefficient error varies between the clinical
functionals. The latter contribution is evaluated
jointly with the pilot-selected counts, as required
by \eqref{eq:pilot-unconditional-variance}.

\begin{table}[htbp]
\centering
\small
\begin{tabular}{p{0.30\linewidth}p{0.59\linewidth}}
\toprule
Contribution & Effect at $C=100$ \\
\midrule
Pilot expenditure
& Cost $10.32$, leaving $89.68$ for estimation;
  continuous-oracle variance factor $1.115$
  relative to the full-budget oracle. \\

Integer allocation
& At most $0.59\%$ additional variance relative
  to the continuous oracle at the remaining budget. \\

Pilot-selected counts
& At most $2.54\%$ additional variance relative
  to the best integer allocation at the remaining
  budget, using the population regression slope. \\

Coefficient estimation
& $0.10$--$6.58\%$ of total exact estimator
  variance across the six responses. \\
\bottomrule
\end{tabular}
\caption{Attribution of the finite-pilot efficiency
loss for the six continuous clinical benchmarks
with $C=100$ and $M=10$. The comparisons
distinguish pilot expenditure, integer allocation,
pilot-selected counts and coefficient estimation.
The coefficient-error contribution is averaged
jointly with the selected allocation.}
\label{tab:variance-attribution}
\end{table}

For repeated estimates and their corresponding variance estimates, define
the calibration ratio
\begin{equation*}
 \mathcal R_V=
 \frac{R^{-1}\sum_{b=1}^R\widehat V^{(b)}}
 {(R-1)^{-1}\sum_{b=1}^R
   (\widehat\mu_H^{(b)}-\overline{\widehat\mu}_H)^2},\qquad
 \overline{\widehat\mu}_H=R^{-1}\sum_{b=1}^R\widehat\mu_H^{(b)}.
\end{equation*}
Figure~\ref{fig:variance-calibration} compares
the mean reported variance with the empirical
variance of the estimator under both response
laws. The ratios cluster around unity, and the
pointwise bootstrap intervals are consistent
with the unbiased variance identity. Each
bootstrap resample retains the association
between an estimate and its reported variance,
thereby accounting for the joint variation of
these quantities across independent runs.

Variance calibration concerns a second moment, while
interval coverage also depends on the distribution of
the studentised estimation error. For the
more-conformal mean and coverage responses and the
less-conformal PRV response, consider normal intervals
with tail probability $\delta\in\{0.10,0.05\}$,
\begin{equation}
 \widehat\mu_H
 \pm z_{1-\delta/2}\sqrt{\widehat V},
 \qquad
 \delta\in\{0.10,0.05\},
 \label{eq:normal-interval}
\end{equation}
where $z_p$ is the standard normal $p$-quantile. Each law and design uses
10000 repetitions at $C=100$, the same charged pilot and paired minima
two, five and ten. Coverage is measured against the exact mean of that law.
Table~\ref{tab:interval-coverage} reports the discrete results, including
binomial Monte Carlo standard errors and interval widths.

\begin{table}[htbp]
\centering
\small
\setlength{\tabcolsep}{3.5pt}
\begin{tabular}{lrrrrrr}
\toprule
Response & Minimum & Median $m_1$ & 90\% coverage & 95\% coverage & Width [Gy] & RMSE ratio \\
\midrule
More Mean & 2 & 2 & $90.30\pm0.30$ & $95.14\pm0.22$ & 0.06145 & 1.000 \\
More Mean & 5 & 5 & $90.47\pm0.29$ & $95.04\pm0.22$ & 0.06240 & 1.014 \\
More Mean & 10 & 10 & $90.27\pm0.30$ & $95.02\pm0.22$ & 0.06427 & 1.042 \\
More $D_{95\%}$ & 2 & 12 & $89.47\pm0.31$ & $94.46\pm0.23$ & 0.10054 & 1.000 \\
More $D_{95\%}$ & 5 & 12 & $89.46\pm0.31$ & $94.47\pm0.23$ & 0.10054 & 0.999 \\
More $D_{95\%}$ & 10 & 12 & $89.55\pm0.31$ & $94.59\pm0.23$ & 0.09994 & 0.993 \\
Less $D_{1\mathrm{cc}}$ & 2 & 18 & $89.85\pm0.30$ & $94.91\pm0.22$ & 0.00872 & 1.000 \\
Less $D_{1\mathrm{cc}}$ & 5 & 18 & $89.85\pm0.30$ & $94.90\pm0.22$ & 0.00872 & 1.000 \\
Less $D_{1\mathrm{cc}}$ & 10 & 18 & $89.87\pm0.30$ & $94.96\pm0.22$ & 0.00872 & 1.000 \\
\bottomrule
\end{tabular}
\caption{Normal-interval coverage in the discrete benchmark at $C=100$, with a ten-pair pilot and 10000 repetitions per design. Coverage percentages include one binomial Monte Carlo standard error. The minimum-two row is the default; the median is the realised main-run paired count. Width is the average length of the 95\% interval. RMSE ratio is relative to the default for the same response.}
\label{tab:interval-coverage}
\end{table}

Table~\ref{tab:interval-coverage} shows that
the normal intervals generally attain coverage
close to their nominal levels. The
more-conformal target-coverage response
exhibits mild undercoverage, with little
improvement from increasing the minimum
number of paired observations.

For mean target dose, a small paired sample
can provide effective uncertainty estimates
because much of the estimator's precision
comes from the additional CCC observations.
Requiring more pairs reallocates resources
away from that stream and does not
necessarily improve interval calibration.

These results distinguish unbiased variance
estimation from the accuracy of a normal
approximation to the studentised estimation
error. The former follows from
Proposition~\ref{prop:posterior-variance},
while the latter depends on the finite-sample
distribution of the estimator and its
estimated variance.

\subsection{Controlled statistical verification}
\label{sec:controlled-protocol}

Controlled distributions separate regression and allocation effects from
the clinical response geometry. They test the variance identities across
signed correlation, weak association and non-Gaussian responses, and show
how the variance safeguard changes the selected design. For independent
standard normal $X,E$, use
\begin{equation}
 L=8+X,\qquad H=10+\rho X+\sqrt{1-\rho^2}\,E,
 \label{eq:gaussian-test-model}
\end{equation}
with exact high mean ten. Table~\ref{tab:controlled-summary} uses
$\rho=0.95$, $-0.95$ and $0.05$. The non-Gaussian case has
$X\sim\mathsf{Unif}[-1,1]$, $L=8+|X|$ and $H=10+|X|+0.1X$, with
high mean 10.5 and correlation $1/\sqrt{1.04}$. The nearly constant case
has standard normal $X$, $H=10+X$ and $L=8+10^{-10}X$. Each uses
10000 repetitions, $M=10$ and $C=100$, with the normalised engine costs
$c_H=1$ and $c_L=0.032$ introduced in Section~\ref{sec:clinical-data}
and the safeguards of Section~\ref{sec:safeguards}.

Table~\ref{tab:controlled-summary} shows
comparable efficiency gains for positive and
negative correlation, consistent with the
dependence of the oracle allocation on
$|\rho|$. The non-Gaussian example also
exhibits the variance reduction predicted
by the general finite-pilot identity.
In contrast, weak correlation can lead to
an inefficient learned allocation when
pilot expenditure is included.

The nearly constant low-fidelity response
illustrates the role of the variance-floor
safeguard. Although the population responses
are perfectly correlated, the floor disables
the control and the estimator uses
high-fidelity-only sampling. This demonstrates
how the practical design depends on the scale
and stability of the estimated response
statistics as well as their correlation.

\begin{figure}[htbp]
\centering
\begin{subfigure}[t]{0.48\textwidth}
\centering
\includegraphics[width=\linewidth]{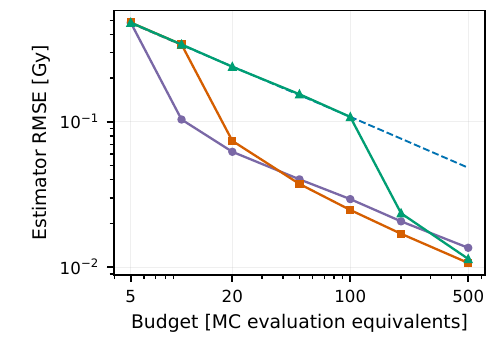}
\caption{Pilot cost and information.}
\label{fig:pilot-rmse}
\end{subfigure}
\hfill
\begin{subfigure}[t]{0.48\textwidth}
\centering
\includegraphics[width=\linewidth]{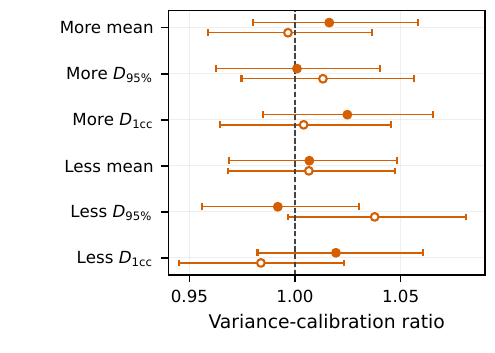}
\caption{Variance calibration at $C=100$.}
\label{fig:variance-calibration}
\end{subfigure}
\par\medskip
\begin{subfigure}[t]{0.48\textwidth}
\centering
\includegraphics[width=\linewidth]{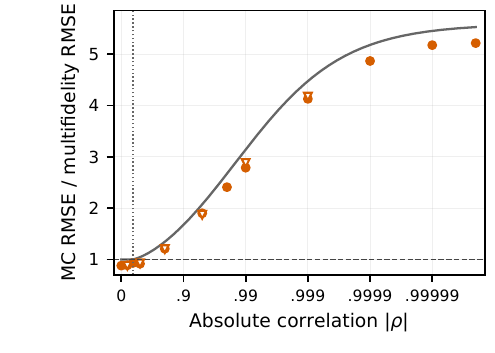}
\caption{Signed correlation and achieved gain.}
\label{fig:correlation-gain}
\end{subfigure}
\hfill
\begin{subfigure}[t]{0.48\textwidth}
\centering
\includegraphics[width=\linewidth]{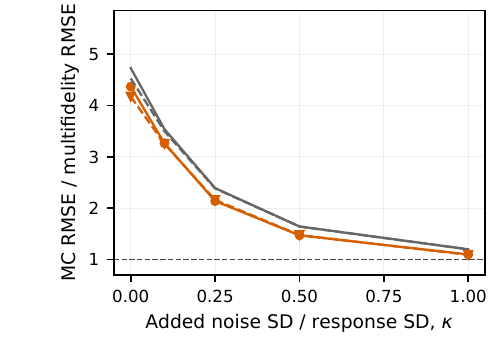}
\caption{Independent scalar-noise sensitivity.}
\label{fig:noise-gain}
\end{subfigure}
\caption{Pilot and statistical diagnostics. (a) More-conformal coverage, 5000 repetitions: purple circles, orange squares and green triangles use pilots 4, 10 and 100; dashed blue is MC-only. (b) All six clinical cases, 5000 repetitions: filled/open orange circles denote discrete/continuous laws, with pointwise 95\% complete-repetition bootstrap intervals. (c,d) Grey curves are population-oracle gains and orange marks are achieved gains at $C=100$. In (c), filled circles/open triangles denote positive/negative Gaussian correlation; the dotted vertical line marks the oracle improvement threshold. Dashed horizontal lines mark unit gain. In (d), circles/triangles denote more-conformal coverage/less-conformal PRV dose; noise SD is relative to response SD. Each controlled point uses 5000 repetitions, with 20000 for the signed 0.999 comparison.}
\label{fig:statistical-diagnostics}
\end{figure}

Figure~\ref{fig:correlation-gain} shows the
transition from weak to strong association.
The achieved gains approach the oracle
prediction as the available cross-engine
correlation increases, while pilot learning
and finite-budget allocation determine the
remaining difference.

For the continuous more-conformal coverage and less-conformal PRV models,
let $\sigma_{H,\rm lin}$ be response standard deviation (SD) and add independent
scalar noise
\begin{equation*}
 H_\kappa(P)=H_{\rm lin}(P)+\eta,\qquad
 \eta\sim\mathcal N(0,\kappa^2\sigma_{H,\rm lin}^2),\qquad
 \kappa\in\{0,0.1,0.25,0.5,1\}.
\end{equation*}
The Gaussian addition is a prescribed scalar sensitivity input, independent
between observations and of the physical input and CCC response. It
preserves the MC mean and covariance with CCC, while
\eqref{eq:correlation-tally} gives the attenuated correlation
\begin{equation*}
 \rho_\kappa=\frac{\rho_0}{\sqrt{1+\kappa^2}},
\end{equation*}
where $\rho_0$ is the interpolant correlation. Figure~\ref{fig:noise-gain} shows the loss of
multifidelity efficiency as independent
high-fidelity response variation increases.
The additional variation raises
$\Var(H_\kappa)$ while leaving its covariance
with the CCC response unchanged. Consequently,
the effective correlation decreases according
to \eqref{eq:correlation-tally}, reducing the
variance reduction available from the control.

This controlled experiment connects the
correlation-attenuation analysis with the
observed efficiency of the learned estimator.
It also demonstrates why correlation must be
assessed for the high-fidelity response
distribution actually being estimated.

\begin{table}[htbp]
\centering
\small
\setlength{\tabcolsep}{3.5pt}
\begin{tabular}{lrrrrrr}
\toprule
Case & $\rho$ & Oracle & Gain & Control [\%] & $n_H$ & Variance ratio [95\% interval] \\
\midrule
Gaussian, positive & 0.950 & 2.07 & 1.87 & 100.0 & 57 & 1.016 [0.986, 1.045] \\
Gaussian, negative & -0.950 & 2.07 & 1.87 & 100.0 & 57 & 1.008 [0.981, 1.038] \\
Gaussian, weak & 0.050 & 1.00 & 0.90 & 36.3 & 89 & 1.023 [0.995, 1.054] \\
Non-Gaussian & 0.981 & 2.69 & 2.38 & 100.0 & 46 & 1.028 [0.992, 1.065] \\
Nearly constant & 1.000 & -- & 0.96 & 0.0 & 89 & 1.019 [0.992, 1.046] \\
\bottomrule
\end{tabular}
\caption{Controlled verification at $C=100$, with ten charged pilot pairs and 10000 repetitions. Oracle gain precedes pilot cost; observed gain is the MC/MF RMSE ratio. Control is the fraction selecting a controlled main run. $n_H$ is the median main-run high-fidelity count, including high-only branches. The final column is mean reported variance divided by empirical estimator variance, with a pointwise 95\% complete-repetition bootstrap interval. The nearly constant control is disabled by the variance floor.}
\label{tab:controlled-summary}
\end{table}
\FloatBarrier

\section{Discussion and conclusion}
\label{sec:discussion}

Expectations of photon dose functionals describe plan quality under
variations in physical and delivery parameters. For nonlinear
dose-volume measures, taking expectations and evaluating the
functional do not commute, so each dose field must be summarised
before averaging. This makes uncertainty assessment computationally
demanding when MC transport is used.  The approach developed here
combines paired MC and CCC dose calculations through an estimated-mean
control variate. Its efficiency depends on the correlation of clinical
dose summaries across uncertain inputs rather than agreement between
the dose engines at individual configurations. Additional CCC
observations estimate the control expectation, preserving the MC
response as the statistical target even when the two engines have
different means.

The mathematical analysis establishes how this construction behaves
when the sampling design is learned from a finite pilot. The oracle
allocation balances response correlation against the relative costs of
the two engines, while the implemented estimator selects both its
regression coefficient and sample counts from the same pilot
observations.  Conditioning on the pilot gives an exact variance
decomposition that separates the oracle variance at the selected
allocation from the additional variance caused by coefficient
estimation.  Averaging jointly over the pilot accounts for the
dependence between these contributions.  The resulting analysis
applies to square-integrable responses, including nonlinear
dose-volume functionals. A bounded regression rule provides
finite-sample stability, and independent main-run observations yield
an unbiased estimator of the variance of the complete procedure.

The numerical investigation demonstrates the effectiveness of this
approach using paired MC and CCC calculations for two vertebral photon
treatment plans. The target mean dose, target coverage and spinal-cord
PRV hot-spot dose exhibit substantial improvements in estimation
precision at matched computational cost, including the expenditure on
pilot learning. Discrete and interpolated response laws provide
exactly computable reference moments against which these improvements
can be assessed.  The response-grid and perturbation-range studies
show how the joint variation of the two engines governs the attainable
gains. The cost and pilot-size experiments further explain the
difference between the population oracle and the efficiency achieved
by a learned allocation. Controlled statistical examples confirm the
roles of correlation magnitude, coefficient estimation and the
safeguards used in the practical estimator.

Accurate uncertainty reporting is an integral part of the
construction. The a posteriori variance estimates agree closely with
empirical estimator variability across the clinical benchmarks, while
the interval-coverage experiments illustrate the additional influence
of finite-sample distributions on normal approximations. The analysis
of MC history variability also identifies a physical factor governing
multifidelity efficiency.  Particle-history fluctuations contribute to
high-fidelity response variance without increasing its covariance with
the deterministic CCC response, thereby reducing the correlation
available for variance reduction. The controlled-noise experiments
demonstrate the corresponding effect on estimation efficiency.

These results establish a cost-aware framework for estimating expected
MC dose functionals using correlated, less expensive clinical dose
calculations. The method combines the computational advantage of CCC
with the statistical target defined by MC transport, while accounting
explicitly for the cost and uncertainty of learning the sampling
design.  It provides a mathematical basis for efficient estimation and
uncertainty quantification of clinically relevant dose-volume measures
under prescribed physical uncertainty.

\section*{Acknowledgements}
DH is supported through an NPL iCASE scholarship. AL and TP are
supported by the EPSRC programme grant Mathematics of Radiation
Transport (MaThRad), EP/W026899/2. This support is gratefully
acknowledged.

\section*{Data and code availability}
The computational code supporting this study will be archived on Zenodo
upon acceptance of the article. The persistent repository identifier will
be supplied when the archive is deposited. 

\printbibliography
\end{document}